\documentclass[11pt,a4paper,twosides]{amsart}
\usepackage{amssymb,amsmath,amsthm,mathrsfs,graphicx,xcolor}
\usepackage{leftidx}
\usepackage{hyperref}
\theoremstyle{plain}
\newtheorem{theorem}{Theorem}[section]

\newtheorem{lemma}[theorem]{Lemma}
\newtheorem{corollary}[theorem]{Corollary}
\newtheorem{proposition}[theorem]{Proposition}

\theoremstyle{remark}
\newtheorem{remark}[theorem]{Remark}

\allowdisplaybreaks[4]

\numberwithin{equation}{section}

\newcommand{\C}{\mathbb{C}}
\newcommand{\R}{\mathbb{R}}

\newcommand{\F}{\mathcal{F}}

\renewcommand{\Im}{\operatorname{Im}}
\renewcommand{\Re}{\operatorname{Re}}
\newcommand{\pt}{\partial}
\DeclareMathOperator*{\sgn}{sgn}

\theoremstyle{definition}

\begin{document}

\title[Global existence and polynomial $L^2$ growth]
{Small-data global existence and polynomial\\
$L^2$ growth for an integrable cubic\\
Schr\"{o}dinger system}

\author{Satoshi Masaki}
\address{Department of Mathematics, 
Faculty of Science, Hokkaido University,
Kita 10, Nishi 8, Kita-Ku, Sapporo, Hokkaido, 060-0810, Japan}
\email{masaki@math.sci.hokudai.ac.jp}

\author{Jun-ichi Segata}
\address{Faculty of Mathematics, Kyushu University, 
Fukuoka, 819-0395, Japan}
\email{segata@math.kyushu-u.ac.jp}

\author{Kota Uriya}
\address{Department of Applied Mathematics, Faculty of Science, 
Okayama University of Science, Okayama, 700-0005, Japan}
\email{uriya@ous.ac.jp}

\maketitle

\begin{abstract}
We study an integrable coupled cubic Schr\"{o}dinger system
in one space dimension, equivalent to the classical AKNS
system.
Under a symmetry relation between its two components,
this system reduces to the nonlocal nonlinear
Schr\"{o}dinger equation introduced by Ablowitz and
Musslimani.
We consider the coupled system without imposing this
relation.
For initial data that are sufficiently small in an
exponentially weighted $L^2$ space, we prove the existence
of a unique global solution without assuming additional
Sobolev regularity.
We derive precise asymptotic formulas as $t\to\pm\infty$,
with remainder estimates in an analytic norm of the
solution profile.
The nonlinear interaction can change both the phase and
the amplitude, producing polynomial amplitude factors
and $L^\infty$ decay slower than the linear rate $t^{-1/2}$.
We also solve the final value problem for small prescribed
asymptotic states in exponentially weighted $L^2$ spaces,
with uniqueness under a decay condition on the asymptotic
remainder.
In particular, we construct solutions with uniformly
bounded $L^2$ norms and solutions whose $L^2$ norms grow
at least as a positive power of time.
The proofs are based on weighted energy estimates with
a time-dependent radius of analyticity.
\end{abstract}

%
%

\section{Introduction}

\subsection{Setup and background}
We consider the long-time behavior of solutions to the following system of nonlinear Schr\"{o}dinger equations:
\begin{equation}
\left\{
\begin{aligned}
&i\partial_t u_1+\frac12\partial_x^2u_1 = -u_1^2 \overline{u_2}, 
\qquad\qquad\qquad t\in\R,\ x\in \R,\\
&i\partial_t u_2+\frac12\partial_x^2u_2  = -\overline{u_1}u_2^2,
\qquad\qquad\qquad t\in\R,\ x\in \R,\\
&(u_1(0,x),u_2(0,x))=(\phi_{0,1}(x),\phi_{0,2}(x)),\qquad x\in \R.
\end{aligned}
\right.
\label{NLS}
\end{equation}
The system \eqref{NLS}, up to a rescaling and a linear change of variables, coincides with the singly-hyperbolic system (SH), one of the twelve standard forms of integrable two-component cubic NLS systems classified in \cite{M26}; see also \cite{M23,MSU} for its appearance as the rank-one hyperbolic case. The system \eqref{NLS} is equivalent to the classical Ablowitz-Kaup-Newell-Segur (AKNS) system, whose Lax formulation is recalled in Ablowitz and Musslimani \cite{AM}.
The nonlocal NLS equation below is obtained from \eqref{NLS} by imposing a symmetry relation between the two components.

More precisely, if $u_2(t,x)=u_1(t,-x)$ in \eqref{NLS}, then $u_1$ satisfies 
the nonlocal nonlinear Schr\"{o}dinger equation
\begin{equation}
i\pt_tu_1(t,x)+\frac12\pt_x^2u_1(t,x) =-u_1(t,x)^2\overline{u_1(t,-x)}.
\label{NNLS}
\end{equation}
Equation (\ref{NNLS}) was introduced by Ablowitz and Musslimani \cite{AM} 
as a new nonlocal reduction of the AKNS 
system. 
 As observed in \cite{AM,RS19}, equation \eqref{NNLS} 
 has several features that contrast with those of the local nonlinear Schr\"{o}dinger equation
\begin{equation}
i\pt_tu+\frac12\pt_x^2u=-|u|^2u.
\label{LNLS}
\end{equation}
More concretely, Ablowitz and Musslimani \cite{AM} noted that 
\eqref{NNLS} does not conserve the $L^2$-norm, 
whereas \eqref{LNLS} conserves it. 
Furthermore, 
Rybalko and Shepelsky \cite{RS19} revealed that 
the temporal decay rate of solutions to \eqref{NNLS} depends 
on both the initial 
data and the ratio $x/t$, whereas the 
decay rate of solutions to \eqref{LNLS} is independent of these quantities 
(see \cite{HN1,O}). Although \eqref{NNLS} lacks favorable conservation laws, 
global existence for small localized initial data has been proved 
by inverse scattering methods.
Rybalko and Shepelsky~\cite{RS23} 
and Zhao and Fan~\cite{ZF} obtained global existence results in weighted
Sobolev spaces, while Takaoka~\cite{T} treated initial data with weaker 
spatial decay. 

In this paper, we study small-data global existence and
long-time asymptotics for the coupled system \eqref{NLS}, without
imposing the nonlocal symmetry relation between its two
components.
The system \eqref{NLS} is invariant under the scaling
\[
(u_1(t,x),u_2(t,x))
\mapsto
\bigl(\lambda u_1(\lambda^2t,\lambda x),
      \lambda u_2(\lambda^2t,\lambda x)\bigr),
\]
where $\lambda>0$. The corresponding scale-invariant homogeneous 
Sobolev space is $\dot H^{-1/2}(\mathbb R)$. Smallness of the initial data 
in $H^1$ or $L^2$ alone does not guarantee global existence. 
Indeed, by rescaling these explicit blow-up solutions, one obtains 
finite-time blow-up solutions with arbitrarily small initial $H^1$ norms, 
as shown by Genoud \cite{G}.

We work in exponentially weighted $L^2$ spaces. 
For $\beta>0$, we define  
\begin{equation}\label{E:Lbeta}
L_\beta^2
=
\left\{
\phi\in L^2(\mathbb R);
\|\phi\|_{L_\beta^2}
:=
\sup_{\substack{a\in\mathbb R\\ |a|\leq\beta}}
\|e^{ax}\phi\|_{L^2}
<\infty
\right\}.
\end{equation}
We also define the corresponding space of analytic functions by $\mathcal H_\beta=\mathcal F L_\beta^2$. More explicitly,
\begin{equation}\label{E:Hbeta}
\mathcal H_\beta
=
\left\{
\phi\in L^2(\mathbb R);
\|\phi\|_{\mathcal H_\beta}
:=
\|\widehat\phi\|_{L_\beta^2}
=
\sup_{\substack{a\in\mathbb R\\ |a|\leq\beta}}
\|e^{a\xi}\widehat\phi\|_{L^2}
<\infty
\right\}.
\end{equation}

Note that the nonlinearity $F=(F_1,F_2)$ of the system \eqref{NLS} satisfies the so-called mass-resonance condition (or gauge invariance):
\[
	F(e^{i\theta}z_1,e^{i\theta}z_2)
	=e^{i\theta} 	F(z_1,z_2), \qquad z_1,z_2\in \C,\,\, \theta \in \R.
\]
Ogawa and Sato~\cite{OS} established a local well-posedness theory in exponentially weighted $L^2$ spaces for NLS systems satisfying a general mass resonance condition, together with an analytic smoothing effect for nonzero times.

In this paper, we prove global existence and obtain precise
long-time asymptotics for (\ref{NLS}) by a PDE approach based on weighted
energy estimates. 
In the scattering theory for nonlinear Schr\"{o}dinger equations, the one-dimensional cubic nonlinearity lies at the borderline between the short-range and long-range regimes.
Hence, it is nontrivial to obtain the long-time behavior of solutions 
(see \cite{HN1,KS,KM,KMSU,LSu,MSU,O} for instance). In these works, 
the initial data are assumed to be small in an algebraically weighted $L^2$ space, 
whereas in the present paper we assume that the initial data are small in an 
exponentially weighted $L^2$ space, without imposing any additional Sobolev regularity. 
This assumption is motivated by the fact that
the nonlinear interaction in (\ref{NLS}) may produce polynomial amplitude
factors, leading to decay slower than the linear rate and
to growth of the $L^2$ norm. We will explain this more precisely at
the end of this section.
We also construct solutions to (\ref{NLS}) exhibiting such growth, 
as well as solutions with bounded
$L^2$ norms; see Corollary~\ref{C:bddcond} below.
A polynomial slowdown of decay has also been established for a
triangular system in~\cite{KMSU}, where one component
satisfies a closed equation and the equation for the other
is linear once the first component is fixed.
In the present system (\ref{NLS}), both components are coupled
nonlinearly.

\subsection{Main result 1: the Initial Value Problem}
Our first main result is as follows. 
For scalar functions, we define the operators $M(t)$ and $D(t)$ by
\begin{align*}
[M(t)f](x)&= e^{\frac{ix^2}{2t}}f(x),
\qquad\qquad\quad(\text{Multiplication})\\ 
\qquad [D(t)f](x)&=|t|^{-\frac12}
f\left(\frac{x}{t}\right)e^{-i\frac{\pi}{2}} e^{i \frac{\pi}4 \sgn t},
\qquad\ (\text{Dilation})
\end{align*}
respectively, for $t\neq0$.
For vector-valued functions, the operators $M(t)$ and $D(t)$ are understood to act componentwise. 

For the initial value problem (\ref{NLS}), we have the following. 

\begin{theorem}\label{thm1}
Let $\beta_0>\beta_\infty>0$. There exists $\varepsilon_0>0$ 
such that if $\phi_0:=(\phi_{0,1},\phi_{0,2})$ satisfies  
\[
	\varepsilon:=\sum_{j=1}^2\|\phi_{0,j}\|_{L^2_{\beta_0}}\le\varepsilon_0,
\]
then there exists a unique global solution
$(u_1,u_2)\in C(\R;L^2 \times L^2)$ 
to (\ref{NLS}) satisfying
\begin{equation}\label{E:thm1bound0}
\sup_{t\in[-1,1]\setminus\{0\}}\|D(t)^{-1} M(t)^{-1} u(t)\|_{\mathcal{H}_{\beta_0} \times \mathcal{H}_{\beta_0}}
\lesssim\varepsilon
\end{equation}
and
\begin{equation}\label{E:thm1bound}
\|D(t)^{-1} M(t)^{-1} u(t)\|_{\mathcal{H}_{\beta_\infty} \times \mathcal{H}_{\beta_\infty}}
\lesssim\varepsilon |t|^{C\varepsilon^2}
\end{equation}
for $|t|\ge1$. 
Furthermore, there exist asymptotic states
\[
\phi_\pm:=(\phi_{\pm,1},\phi_{\pm,2})
\in L^2_{\beta_\infty}\times L^2_{\beta_\infty}
\]
such that
\begin{equation}\label{E:mainasymp}
	\| D(t)^{-1}M(t)^{-1} (u(t)-u_{\mathrm{ap}}^+(t))  \|_{\mathcal{H}_{\beta_\infty} \times \mathcal{H}_{\beta_\infty}} \le C \varepsilon t^{-1+C\varepsilon^2} (\log t)^3 
\end{equation}
for $t\ge2$
and
\begin{equation}\label{E:mainasymp2}
	\| D(t)^{-1}M(t)^{-1} (u(t)-u_{\mathrm{ap}}^-(t))  \|_{\mathcal{H}_{\beta_\infty} \times \mathcal{H}_{\beta_\infty}} \le C \varepsilon |t|^{-1+C\varepsilon^2} (\log |t|)^3 
\end{equation}
for $t\le-2$
, where $u_{\mathrm{ap}}^\pm =( u_{\mathrm{ap},1}^\pm , u_{\mathrm{ap},2}^\pm)$ 
are defined by
\begin{equation}\label{E:defuap} 
\begin{aligned}
u_{\mathrm{ap},1}^\pm (t)
&=M(t)D(t)
\left[\widehat{\phi}_{\pm ,1}\exp\Bigl(\pm i\,
\widehat{\phi}_{\pm ,1}\,
\overline{\widehat{\phi}_{\pm ,2}}
\log |t| \Bigr)\right],\\
u_{\mathrm{ap},2}^\pm (t)
&=M(t)D(t)
\left[
\widehat{\phi}_{\pm,2}\,
\exp\Bigl(
\pm i\,
\overline{\widehat{\phi}_{\pm,1}}\,
\widehat{\phi}_{\pm,2}
\log |t|
\Bigr)
\right].
\end{aligned}
\end{equation}
For all $\pm t\geq1$, the two functions inside the brackets in \eqref{E:defuap} belong to $\mathcal H_{\beta_\infty}$.
\end{theorem}

\begin{remark}
For a more precise description of the function spaces to which the solution $u$ belongs, see Remark \ref{R:solution_space}.
\end{remark}

The forward asymptotic profiles in Theorem~\ref{thm1} were formally
derived by Okamoto and Uriya~\cite[Remark~2.1]{OU} for the
corresponding coupled system with a real nonlinear
coefficient. They identified the polynomial amplitude
factors and noted that their approach did not establish
the asymptotic formula when these factors lead to decay
slower than the linear rate $t^{-1/2}$.

Theorem~\ref{thm1} establishes these asymptotics for global solutions
of the coupled initial value problem \eqref{NLS} arising from
small exponentially weighted $L^2$ initial data, including
the regime in which the nonlinear correction changes the
amplitude. It also provides a quantitative estimate of
the asymptotic remainder in an analytic norm of the profile.

\begin{remark}
We refer to the map 
\[
	\mathcal{W}_{\pm}^{-1}: \phi_0 \mapsto \phi_{\pm}
\]
as a \emph{modified inverse wave operator}.
The above theorem implies that this map is defined from a small ball of $L^2_{\beta_0}\times L^2_{\beta_0}$ to $L^2_{\beta_\infty}\times L^2_{\beta_\infty}$.
\end{remark}
\begin{remark}\label{R:asymp}
We briefly explain what can be deduced from the asymptotic estimate \eqref{E:mainasymp}.
For simplicity, we consider only $t\geq2$. 
Throughout this remark, $k$ denotes a nonnegative integer.
Let $\beta'\in[0,\beta_\infty)$ be arbitrary. We have the elementary inequality
\[
	|x|^k e^{\beta'|x|}
	\lesssim_{\beta_\infty-\beta',k}
	e^{\beta_\infty|x|}
	=
	\sup_{|a|\le \beta_\infty}|e^{ax}|.
\]
It therefore follows that
\[
	\left\|
	\partial_x^k D(t)^{-1}M(t)^{-1}
	\bigl(u(t)-u_{\mathrm{ap}}^+(t)\bigr)
	\right\|_{\mathcal{H}_{\beta'}\times \mathcal{H}_{\beta'}}
\]
is bounded by a constant multiple of the left-hand side of \eqref{E:mainasymp}.

In particular, by taking $\beta'=0$ and applying the above estimate for $0\leq\ell\leq k$, we obtain
\[
\left\|
D(t)^{-1}M(t)^{-1}
\bigl(u(t)-u_{\mathrm{ap}}^+(t)\bigr)
\right\|_{H^{\ell}\times H^{\ell}}
\longrightarrow0
\qquad\text{as }t\to\infty.
\]
 Moreover, combining this observation with the Sobolev embedding theorem, we see that, for every $k\ge0$ and $p\in[2,\infty]$,
\[
	\sum_{j=1}^2
	\left\|
	\partial_x^k D(t)^{-1}M(t)^{-1}
	\bigl(u_j(t)-u_{\mathrm{ap},j}^+(t)\bigr)
	\right\|_{L^p}
\]
is also bounded by a constant multiple of the left-hand side of \eqref{E:mainasymp}.

Finally, using
\[
	J(t)=x+it\partial_x
\]
and the identity
\[
	J(t)^kM(t)D(t)=M(t)D(t)(i\partial_x)^k,
\]
together with the $L^p$ scaling property of $D(t)$, the last estimate can be rewritten in terms of the original variables as
\begin{equation}\label{E:Lpasymp}
\begin{aligned}
	&t^{\frac12-\frac1p}
	\left\|
	J(t)^k u_1(t)
	-
	M(t)D(t)(i\partial_x)^k
	\left[
	\widehat{\phi}_{+,1}
	\exp\Bigl(
	i\,
	\widehat{\phi}_{+,1}\,
	\overline{\widehat{\phi}_{+,2}}
	\log t
	\Bigr)
	\right]
	\right\|_{L^p}
	\\
	&\quad+
	t^{\frac12-\frac1p}
	\left\|
	J(t)^k u_2(t)
	-
	M(t)D(t)(i\partial_x)^k
	\left[
	\widehat{\phi}_{+,2}
	\exp\Bigl(
	i\,
	\overline{\widehat{\phi}_{+,1}}\,
	\widehat{\phi}_{+,2}
	\log t
	\Bigr)
	\right]
	\right\|_{L^p}
	\\
	&\le
	C\varepsilon t^{-1+C\varepsilon^2}(\log t)^3 .
\end{aligned}
\end{equation}
Likewise, \eqref{E:thm1bound} yields corresponding bounds for the solution.
\end{remark}

\subsection{Main result 2: the Final Value Problem}

%

A distinctive feature of the system (\ref{NLS}) is that the coefficient of 
the logarithmic phase correction in Theorem \ref{thm1} 
is not necessarily real-valued. Thus, unlike the usual long-range modified scattering 
\cite{HN1,O}, the nonlinear correction may affect not only the phase but also the amplitude of the solution.
Let
\[
	\Phi(\xi) = \widehat{\phi}_{+,1} (\xi) \overline{\widehat{\phi}_{+,2} (\xi)}.
\]
We then have
\[
	|e^{i\Phi \log t}| = e^{-\Im \Phi \log t}= t^{-\Im \Phi}
\]
and
\[
	|e^{i\overline{\Phi} \log t}| = e^{\Im \Phi \log t}= t^{\Im \Phi}.
\]
The asymptotic estimate \eqref{E:Lpasymp} shows that, if $\Im\Phi\not\equiv0$, at least one component fails to satisfy the linear $L^p$ bound $O(t^{-1/2+1/p})$, for every $p\in[2,\infty]$. In particular, its $L^2$ norm tends to infinity as $t\to\infty$. If $\Im\Phi\equiv0$, the nonlinear correction affects only the phase, and the solution exhibits the usual long-range modified scattering behavior.


In the initial value problem (\ref{NLS}), the asymptotic state is
determined by the initial data, and its pointwise structure
is not prescribed directly.
We therefore consider the final value problem with a
prescribed asymptotic state.
This allows us, in particular, to impose the condition
$\operatorname{Im}\Phi\equiv0$ exactly and to construct
solutions with the corresponding asymptotic behavior.

We consider the final value problem 
\begin{equation}
\left\{
\begin{aligned}
&i\partial_t u_1+\frac12\partial_x^2u_1 = -u_1^2 \overline{u_2}, 
\qquad\qquad\qquad t\in\R,\ x\in \R,\\
&i\partial_t u_2+\frac12\partial_x^2u_2  = -\overline{u_1}u_2^2,
\qquad\qquad\qquad t\in\R,\ x\in \R,\\
&u_1(t)-u_{\mathrm{ap},1}^+(t)\to0,\qquad 
u_2(t)-u_{\mathrm{ap},2}^+(t)\to0\qquad\text{as}\ t\to\infty,
\end{aligned}
\right.
\label{FVP}
\end{equation}
for a given asymptotic state $\phi_+:=(\phi_{+,1},\phi_{+,2})\in L^2_{\beta_\infty}\times L^2_{\beta_\infty}$ and the asymptotic profile $u_{\mathrm{ap}}^+$ given in \eqref{E:defuap}.

We can also consider an analogous problem as $t\to-\infty$ with a prescribed asymptotic state $\phi_-$. By time-reversal symmetry, this problem can be treated in the same way. We therefore consider only the problem as $t\to+\infty$.

For (\ref{FVP}), we have the following. 

\begin{theorem}\label{thm2}
Let $\beta_\infty>\beta_0>0$ and
$\alpha_0\in(0,1/2)$.
Then there exists $\varepsilon_1=\varepsilon_1(\beta_\infty,\beta_0,\alpha_0)>0$ such that  the following property holds.
For a given $\phi_+ := (\phi_{+,1},\phi_{+,2}) \in L^2_{\beta_\infty}\times L^2_{\beta_\infty}$, define
\[
	\varepsilon := \sum_{j=1}^2 \| \phi_{+,j} \|_{L^2_{\beta_\infty}}.
\]
If $\varepsilon\le \varepsilon_1$ then there exists a global solution 
$(u_1,u_2)\in C([0,\infty);L^2\times L^2)$ to (\ref{FVP}) satisfying 
\begin{equation}\label{E:thm2bound0}
\|D(t)^{-1} M(t)^{-1} u(t)\|_{\mathcal{H}_{\beta_0} \times \mathcal{H}_{\beta_0}}
\lesssim\varepsilon \langle t \rangle^{C\varepsilon^2}
\end{equation}
for $t>0$
and
\begin{equation}\label{E:FVPasym}
\sum_{j=1}^2 \left\| D(t)^{-1}M(t)^{-1}(u_j-u_{\mathrm{ap},j}^+)\right\|_{\mathcal{H}_{\beta_0}}
\lesssim \varepsilon t^{-1+C\varepsilon^2}(\log t)^3 ,
\end{equation}
for $t\ge 2$, where $u_{\mathrm{ap}}^+$ is defined as in \eqref{E:defuap} in 
Theorem \ref{thm1} from the above $\phi_+$. 
The solution is unique in the following sense. Let $\widetilde{u}=(\widetilde{u}_1,\widetilde{u}_2)$ be another solution to \eqref{FVP} on $[T_0,\infty)$ for some $T_0\ge2$. Suppose that there exists $C_0>0$ such that
\[
\sum_{j=1}^2
\left\|
D(t)^{-1}M(t)^{-1}
\bigl(\widetilde{u}_j(t)-u_{\mathrm{ap},j}^+(t)\bigr)
\right\|_{\mathcal H_{\beta_0}}
\le C_0 t^{-\alpha_0}
\]
for all $t\ge T_0$. Then $\widetilde{u}$ admits a unique extension to $[0,\infty)$, and this extension coincides with $u$.
\end{theorem}

\begin{corollary}\label{C:bddcond}
Under the assumption of Theorem \ref{thm2}, we also suppose that $\phi_{+,1}$ and $\phi_{+,2}$ satisfy
\[
	\Im (\widehat{\phi}_{+,1} \overline{\widehat{\phi}_{+,2}}) \equiv 0.
\]
Then the solution $u(t)$ given in Theorem \ref{thm2} satisfies
\begin{equation}
	\sup_{t>0} \|u(t)\|_{L^2 \times L^2} \lesssim \varepsilon.
	\label{case1}
\end{equation}
Otherwise, there exist $c>0$ and $C>0$ such that
\begin{equation}
	\|u(t)\|_{L^2 \times L^2} \ge Ct^c
	\label{case2}
\end{equation}
for large $t$.
\end{corollary}
The former case (\ref{case1}) corresponds to the usual long-range scattering 
\cite{HN1,O}, 
where the nonlinear interaction produces only a logarithmic phase correction.
\begin{remark}
Theorem \ref{thm2} also allows us to define the modified wave operator
\[
\mathcal W_+:\phi_+\mapsto\phi_0:=(u_1(0),u_2(0))
\]
on a sufficiently small ball in $L^2_{\beta_\infty}\times L^2_{\beta_\infty}$, with values in $L^2_{\beta_0}\times L^2_{\beta_0}$.

Now let $\beta_{+\infty}>\beta_{-\infty}>0$, and choose
\[
\beta_0\in(\beta_{-\infty},\beta_{+\infty}).
\]
For sufficiently small data, we can compose $\mathcal W_+$ with the modified inverse wave operator in Theorem \ref{thm1} to define the inverse modified scattering operator
\[
S_-:=\mathcal W_-^{-1}\circ\mathcal W_+
:\phi_+\mapsto\phi_0\mapsto\phi_-.
\]
This map is defined on a sufficiently small ball in
$L^2_{\beta_{+\infty}}\times L^2_{\beta_{+\infty}}$, with values in
$L^2_{\beta_{-\infty}}\times L^2_{\beta_{-\infty}}$.

By time-reversal symmetry, an analogous construction applies when
\[
\beta_{-\infty}>\beta_0>\beta_{+\infty}>0.
\]
It gives the modified wave operator
$\mathcal W_-:\phi_-\mapsto\phi_0$ and the modified scattering operator
\[
S_+:=\mathcal W_+^{-1}\circ\mathcal W_-:\phi_-\mapsto\phi_0\mapsto\phi_+,
\]
again on sufficiently small balls.
\end{remark}

We now explain the main difficulty in proving Theorems \ref{thm1} 
and \ref{thm2} and our strategy for overcoming it.
To derive the asymptotic behavior of solutions to (\ref{NLS}), 
we study the asymptotics of 
$v_j(t,\xi):=[D(t)^{-1}M(t)^{-1}u_j](t,\xi)$, $j=1,2$. 
From (\ref{NLS}) 
we see that $(v_1,v_2)$ satisfies
\begin{equation*}
    \left\{
\begin{aligned}
i\pt_tv_1&=-\dfrac1tv_1^2\overline{v_2}-\dfrac{1}{2t^2}\pt_{\xi}^2v_1
=-\dfrac1tv_1^2\overline{v_2}+o(t^{-1}),\\
i\pt_tv_2&=-\dfrac1t\overline{v_1}v_2^2-\dfrac{1}{2t^2}\pt_{\xi}^2v_2
=-\dfrac1t\overline{v_1}v_2^2+o(t^{-1})
\end{aligned}
    \right.
\end{equation*}
as $t\to\infty$. Hence we expect that $(v_1,v_2)$ behaves like the 
solution to the system of ordinary differential equations:
\begin{equation*}
    \left\{
\begin{aligned}
i\pt_tV_1&=-\dfrac1tV_1^2\overline{V_2},\\
i\pt_tV_2&=-\dfrac1t\overline{V_1}V_2^2
\end{aligned}
    \right.
\end{equation*}
which can be solved explicitly as
\begin{equation*}
    \left\{
\begin{aligned}
V_1(t,\xi)&=V_1(1,\xi)e^{iV_1(1,\xi)\overline{V_2(1,\xi)}\log t},\\
V_2(t,\xi)&=V_2(1,\xi)e^{i\overline{V_1(1,\xi)}V_2(1,\xi)\log t}.
\end{aligned}
    \right.
\end{equation*}
Since $V_1\overline{V_2}$ and $\overline{V_1}V_2$ 
are not necessarily real-valued, 
$(v_1,v_2)$ (and the solution $(u_1,u_2)$ to (\ref{NLS}))  
may exhibit slower time decay than the corresponding free solution. 
This prevents us from applying 
the standard energy method. To overcome this difficulty, we combine 
the local theory developed by Ogawa and Sato \cite{OS} 
with an energy argument of the type employed by Hayashi, Kaikina, and Naumkin \cite{HKN}. 
We then extend the solution globally by allowing the radius of analyticity to decrease in time. 
For the final value problem (\ref{FVP}), we apply a fixed-point argument 
to the remainder around the prescribed asymptotic profile, 
with the final condition imposed at $t=\infty$. Here the radius of analyticity 
decreases as we move backward in time, or equivalently, increases with $t$. 
We then use the local theory to extend the solution back to $t=0$. Applying Theorem \ref{thm1} and identifying the resulting asymptotic state with the prescribed one gives the refined 
asymptotic estimate \eqref{E:FVPasym}. 
In both problems, the prescribed data are assumed to be sufficiently small in exponentially weighted $L^2$ spaces.

\begin{remark}\label{R:derivation}
We consider the following system of nonlinear Schr\"{o}dinger equations:
\begin{equation}
\left\{
\begin{aligned}
& i\pt_tv_1+\frac12\pt_x^2v_1 = -(|v_1|^2-|v_2|^2)v_1+2\Re(v_1\overline{v}_2)v_2,\\
& i\pt_tv_2+\frac12\pt_x^2v_2 = -2\Re(v_1\overline{v}_2)v_1-(|v_1|^2-|v_2|^2)v_2,
\end{aligned}
\right.\label{NLS1}
\end{equation}
which appears in \cite{MSU} as the rank-one hyperbolic case. 
For the solution $(v_1,v_2)$ to (\ref{NLS1}), we define
\begin{equation*}
\left\{
\begin{aligned}
&u_1:=v_1+iv_2,\\
&u_2:=v_1-iv_2.
\end{aligned}
\right.
\end{equation*}
Then we see that $(u_1,u_2)$ satisfies (\ref{NLS}). 
Therefore by Theorem \ref{thm1}, we are able to 
obtain the large time asymptotics of 
the small solution to (\ref{NLS1}).
\end{remark}

%

This paper is organized as follows. In Section~2, 
we introduce the linear operators and the function spaces used throughout this paper,  
and establish the local well-posedness of (\ref{NLS}) in the framework of analytic function spaces. 
In Section~3, we prove Theorem~\ref{thm1} for the initial value problem (\ref{NLS}). 
In Section~4, we prove Theorem~\ref{thm2} for the final value problem (\ref{FVP}).

\section{Preliminaries}

\subsection{Linear operators}
We introduce some notation. 
Let $\{U(t)\}_{t\in\R}$ be an $L^2$-unitary group generated by 
$i\pt_x^2/2$. 
Recall that
\[
	J(t) = x + it \partial_x.
\]
Note that $J(t)$ has different representations:
\[
	J(t) = U(t)xU(-t)= M(t) D(t)(i \partial_x) D(t)^{-1}M(t)^{-1} ,
\]
where the first formula is valid for all $t\in\R$, while the second is valid for $t\neq0$.
The second formula immediately gives
\[
	J(t)^kM(t)D(t) = M(t) D(t)(i \partial_x)^k , \qquad k=0,1,2,\dots,
\]
which appears in Remark \ref{R:asymp}.

For any $a\in\R$, we define $e^{aJ(t)}$ on its natural
domain in $L^2(\R)$ by
\begin{equation}\label{E:aJformula}
e^{aJ(t)}
:= U(t)e^{ax}U(-t)
= M(t)D(t)e^{ia\partial_x}D(t)^{-1}M(t)^{-1},
\end{equation}
where the definition is valid for all $t\in\R$, and
the second equality holds for $t\neq0$.
By \eqref{E:aJformula} and the unitarity of $M(t)$ and $D(t)$
on $L^2(\R)$, we obtain
\begin{equation}\label{E:uvbridge}
\sup_{a\in[-\beta,\beta]}
\|e^{aJ(t)}u\|_{L^2}
\sim
\|D(t)^{-1}M(t)^{-1}u\|_{\mathcal H_\beta}
\end{equation}
for $\beta\ge0$ and $t\neq0$, with constants independent of $t$.

\subsection{Function spaces} 
As in Hoshino-Ozawa \cite{HO0,HO1}, 
for $\beta\ge0$, 
we introduce a time-dependent function space 
\[
	\mathcal{X}_\beta(t):=\left\{ \phi \in L^2(\R) ;
	\|\phi\|_{\mathcal{X}_\beta(t)}:=
	\sup_{a\in[-\beta,\beta]} \| e^{aJ(t)} \phi\|_{L^2} <\infty \right\}.
\]
We see from \eqref{E:aJformula} that
\[
	\| \phi\|_{\mathcal{X}_\beta(t)}
	= \sup_{a\in[-\beta,\beta]} \|e^{ax} U(-t)\phi\|_{L^2}
	= \| U(-t)\phi\|_{L^2_\beta}.
\]
In particular, $\mathcal{X}_\beta(0)= L^2_\beta$.
For an interval $I\subset\R$, we define $C(I;\mathcal{X}_\beta)$
to be the set of functions $\phi:I\to L^2(\R)$ such that the map
\[
    I\ni t\mapsto U(-t)\phi(t)\in L^2_\beta
\]
is continuous.
Although $\mathcal{X}_\beta(t)$ depends on time, we omit
the argument $(t)$ when it agrees with the time variable
of the function whose norm is taken.
With this convention, we define $L^p(I;\mathcal{X}_\beta)$
and similar spaces in the usual way.

\begin{remark}\label{R:solution_space}
With this notation, we see that the solutions given in Theorem~\ref{thm1} belong to 
\[
	C([-1,1];\mathcal{X}_{\beta_0}\times \mathcal{X}_{\beta_0})
	\cap C(\mathbb{R};\mathcal{X}_{\beta_\infty}\times \mathcal{X}_{\beta_\infty}).
\]
Further, the solutions given in Theorem~\ref{thm2} belong to
\[
	C([0,\infty);\mathcal{X}_{\beta_0}\times \mathcal{X}_{\beta_0}).
\]
\end{remark}

We next introduce analytic function spaces with a Sobolev regularity parameter.
For $\alpha\in\R$ and $\beta\ge0$ , we define the analytic 
function space ${{\mathcal H}}^{\alpha}_{\beta}$ by
\begin{equation}
{{\mathcal H}}^{\alpha}_{\beta}
=\left\{\phi\in {{\mathcal S}}'(\R) ; \|\phi\|_{{{\mathcal H}}^{\alpha}_{\beta}}
=\|\langle\xi\rangle^{\alpha}e^{\beta|\xi|}\widehat{\phi}\|_{L_{\xi}^2}
<\infty\right\}.\label{H}
\end{equation}
We write $\mathcal{H}_\beta=\mathcal{H}_\beta^0$
and use the above norm in what follows.
This norm is equivalent to the one in \eqref{E:Hbeta}.
For any $0\le\beta_1<\beta_2$ and $\alpha\in\R$, we have
the embedding
$\mathcal{H}_{\beta_2}\hookrightarrow\mathcal{H}_{\beta_1}^\alpha$,
namely,
\[
	\| \phi \|_{\mathcal{H}_{\beta_1}^\alpha} \lesssim \| \phi \|_{\mathcal{H}_{\beta_2}}
\]
for all $\phi \in \mathcal{H}_{\beta_2}$,
where the implicit constant depends on $\beta_2-\beta_1$ and $\alpha$.
Similarly, one has
\[
	\| \phi \|_{\mathcal{H}_{\beta}^{\alpha_1}} \lesssim \| \phi \|_{\mathcal{H}_{\beta}^{\alpha_2}}
\]
for $\beta>0$ and $\alpha_1 \le \alpha_2$.
As in the usual Sobolev spaces, $\mathcal{H}_\beta^\alpha$
is an algebra if $\alpha>1/2$.
More precisely, there exists $C=C(\alpha)>0$ such that
\[
    \|fg\|_{\mathcal{H}_\beta^\alpha}
    \le C\|f\|_{\mathcal{H}_\beta^\alpha}
    \|g\|_{\mathcal{H}_\beta^\alpha}.
\]

For $\alpha\in\R$ and $\beta\ge0$, we further define
\[
    \mathcal{X}_\beta^\alpha(t)
    :=
    \left\{
    \phi\in L^2(\R);
    \|\phi\|_{\mathcal{X}_\beta^\alpha(t)}
    :=
    \sup_{a\in[-\beta,\beta]}
    \|\langle J(t)\rangle^\alpha e^{aJ(t)}\phi\|_{L^2}
    <\infty
    \right\},
\]
where
\[
    \langle J(t)\rangle^\alpha
    :=U(t)\langle x\rangle^\alpha U(-t).
\]
The definition immediately gives
\[
    \|f\|_{\mathcal{X}_{\beta_1}^\alpha(t)}
    \lesssim
    \|f\|_{\mathcal{X}_{\beta_2}(t)}
\]
for $0\le\beta_1<\beta_2$ and $\alpha\in\R$.
We also have
\[
    \|f\|_{\mathcal{X}_\beta^{\alpha_1}(t)}
    \lesssim
    \|f\|_{\mathcal{X}_\beta^{\alpha_2}(t)}
\]
for $\beta\ge0$ and $\alpha_1\le\alpha_2$.
Moreover, as in \eqref{E:uvbridge}, we have
\[
    \|f\|_{\mathcal{X}_\beta^\alpha(t)}
    \sim
    \|D(t)^{-1}M(t)^{-1}f\|_{\mathcal{H}_\beta^\alpha}
\]
for $t\neq0$, where the implicit constants are independent of $t$.
\begin{lemma}\label{L:GN}
For any $\beta\ge0$, $r\in[2,\infty)$, and $t\neq0$, we have
\[
	\sup_{a\in[-\beta,\beta]}\| e^{aJ(t)} f \|_{L^r} \lesssim |t|^{\frac1r-\frac12} \| f \|_{\mathcal{X}_\beta^{\frac12-\frac1r}},
\]
where the implicit constant is independent of $t$.
Moreover, for any $\nu>0$, there exists $C_\nu>0$ such that
\[
	\sup_{a\in[-\beta,\beta]}\| e^{aJ(t)} f \|_{L^\infty} \lesssim |t|^{-\frac12} \min(C_\nu \| f \|_{\mathcal{X}_\beta^{\frac12+\nu}}, \|f\|_{\mathcal{X}_\beta}^\frac12 \|f\|_{\mathcal{X}_\beta^{1}}^\frac12 )
\]
for $t\neq0$.
\end{lemma}
\begin{proof}
For each $a\in \R$, $r\in [2,\infty]$, and $t\neq0$, we see from \eqref{E:aJformula} that
\[
	\| e^{aJ(t)} f \|_{L^r}
	= |t|^{-\frac12+\frac1r} \| e^{ia\partial_x} D(t)^{-1} M(t)^{-1} f \|_{L^r}
\]
for $t\neq0$.
Hence, if $r<\infty$ then the Sobolev embedding shows that 
\begin{align*}
	\| e^{ia\partial_x} D(t)^{-1} M(t)^{-1} f \|_{L^r}
	&\lesssim \| \langle i\partial_x \rangle^{\frac12-\frac1r} e^{ia\partial_x} D(t)^{-1} M(t)^{-1} f \|_{L^2}\\
	&=\|\langle J(t)\rangle^{\frac12-\frac1r} e^{aJ(t)}f\|_{L^2}.
\end{align*}
Hence, taking the supremum with respect to $a$ over $[-\beta,\beta]$, we obtain the first estimate.
The second estimate is proved similarly; when $r=\infty$, we have
\begin{align*}
	\| e^{ia\partial_x} D(t)^{-1} M(t)^{-1} f \|_{L^\infty}
	&\lesssim_\nu \| \langle i\partial_x \rangle^{\frac12+\nu} e^{ia\partial_x} D(t)^{-1} M(t)^{-1} f \|_{L^2}\\
	&=\|\langle J(t)\rangle^{\frac12+\nu} e^{aJ(t)}f\|_{L^2}
\end{align*}
for all $\nu>0$ and
\begin{align*}
	\| e^{ia\partial_x} D(t)^{-1} M(t)^{-1} f \|_{L^\infty}
	&\lesssim \|  e^{ia\partial_x} D(t)^{-1} M(t)^{-1} f \|_{L^2}^\frac12 \\
	&\qquad \times \|  \partial_x  e^{ia\partial_x} D(t)^{-1} M(t)^{-1} f \|_{L^2}^\frac12\\
	&\le \| e^{aJ(t)}f\|_{L^2}^\frac12
	\|\langle J(t)\rangle e^{aJ(t)}f\|_{L^2}^\frac12
\end{align*}
by the Sobolev embedding and Gagliardo-Nirenberg inequality, respectively.
We obtain the result by taking the supremum with respect to $a$.
\end{proof}

%
%

\subsection{Local existence result}
In this subsection, we recall the result of Ogawa and Sato \cite{OS}
and establish local well-posedness of (\ref{NLS}) in the framework of
$\mathcal{X}_\beta(t)$.
In the proofs of the main results, we extend solutions to (\ref{NLS}) 
while allowing the radius of analyticity to vary with time.
The energy estimates used there give bounds in $L^2$-based spaces.
We therefore also establish unconditional uniqueness
in the larger $L^2$-based space $\mathcal{X}_0^{1/6}(t)$.

\begin{lemma}\label{L:LWP}
Let $\beta>0$ and $t_0 \in \R$. 
For any $T>0$,
there exists $\delta_*>0$ such that if
\[
	\delta:= \sum_{j=1}^2 \| \phi_{t_0,j} \|_{\mathcal{X}_\beta(t_0)} \le \delta_*
\]
then there exists a unique solution $u\in C([t_0-T,t_0+T];\mathcal{X}_{\beta}\times\mathcal{X}_{\beta})$ to \eqref{NLS} subject to the condition
\[
	(u_1(t_0),u_2(t_0)) = (\phi_{t_0,1},\phi_{t_0,2})
\]
such that
\[
	\sum_{j=1}^2 \| u_j \|_{L^\infty([t_0-T,t_0+T];\mathcal{X}_\beta)} 
	\le C \delta.
\]
For $t\in [t_0-T,t_0+T]\setminus\{0\}$, $u(t)$ is real analytic.
\end{lemma}

For the present system, the result of Ogawa and Sato \cite{OS}
corresponds to the case $t_0=0$ and $\beta=1$.
They prove local existence for initial data of arbitrary size,
with the existence time depending on the data.
Here we prescribe $T>0$ first and require the data
to be sufficiently small.
The same proof applies to arbitrary $t_0\in\R$ and $\beta>0$
and gives Lemma \ref{L:LWP}.
\begin{proof}
We briefly outline the proof.
Set $I=[t_0-T,t_0+T]$, and let $F=(F_1,F_2)$ denote
the nonlinearity in \eqref{NLS}.
A solution $u=(u_1,u_2)$ on $I$ satisfies Duhamel's formula
\[
    u(t)
    =U(t-t_0)u(t_0)
    -i\int_{t_0}^{t}U(t-s)F(u_1,u_2)(s)\,ds
\]
for $t\in I$.
Using the identity
\[
    e^{aJ(t_1)}U(t_1-t_2)
    =U(t_1)e^{ax}U(-t_2)
    =U(t_1-t_2)e^{aJ(t_2)},
\]
we obtain
\[
    e^{aJ(t)}u(t)
    =U(t-t_0)e^{aJ(t_0)}u(t_0)
    -i\int_{t_0}^{t}
    U(t-s)e^{aJ(s)}F(u_1,u_2)(s)\,ds.
\]
For the gauge-invariant cubic nonlinearities in \eqref{NLS},
we have
\[
    e^{aJ(s)}F_1(u_1,u_2)(s)
    =-(e^{aJ(s)}u_1(s))^2
    \overline{e^{-aJ(s)}u_2(s)}
\]
and
\[
    e^{aJ(s)}F_2(u_1,u_2)(s)
    =-\overline{e^{-aJ(s)}u_1(s)}
    (e^{aJ(s)}u_2(s))^2.
\]
Thus, Tsutsumi's standard construction of $L^2$ solutions 
\cite{Tsutsumi} 
based on the Strichartz estimates gives a solution in
$C(I;\mathcal{X}_\beta)^2$.
Here we use an auxiliary norm of the form
\[
    \sup_{a\in[-\beta,\beta]}
    \|e^{aJ(t)}u(t)\|_{L^6_{t,x}},
\]
where the space-time norm is taken over $I\times\R$.

The fixed-point argument gives uniqueness in the auxiliary
Strichartz class.
Uniqueness in $C(I;\mathcal{X}_\beta)^2$ follows from
Lemma \ref{L:unique} below and the embedding
$\mathcal{X}_\beta\hookrightarrow\mathcal{X}_0^{1/6}$.
\end{proof}

We now turn to the unconditional uniqueness used in the proof
of Lemma \ref{L:LWP}.
We first specify what we mean by a solution in this class.
The $\mathcal{X}_\beta$ solutions constructed above are standard
$L^2$ solutions belonging to the auxiliary Strichartz class.

Let $I\subset\R$ be an interval.
We call a function
$u\in C(I;\mathcal{X}_0^{1/6})^2$
a solution to \eqref{NLS} if
\[
    u(t)
    =U(t-t_1)u(t_1)
    -i\int_{t_1}^{t}U(t-s)F(u(s))\,ds
\]
holds in $(L^2)^2$ for all $t,t_1\in I$.
Every term in this formula belongs to $C(I;(L^2)^2)$
as a function of $t$.
This is clear for the left-hand side and the homogeneous term.
Let us check it for the Duhamel term.
By Lemma \ref{L:GN}, we have
\[
    \|u(t)\|_{(L^3)^2}
    \lesssim
    |t|^{-1/6}
    \|u(t)\|_{(\mathcal{X}_0^{1/6}(t))^2}
\]
for $t\neq0$.
Since the $\mathcal{X}_0^{1/6}$ norm of $u(t)$ is bounded
on every compact interval $K\subset I$, we obtain
\[
    F(u)\in L^{4/3}(K;(L^1)^2).
\]
The inhomogeneous Strichartz estimate and the strong continuity
of $U(t)$ therefore show that the Duhamel term belongs to
$C(I;(L^2)^2)$.
A further application of the Strichartz estimates gives
$u\in L^4_{\mathrm{loc}}(I;(L^\infty)^2)$.

\begin{remark}
The space $\mathcal{X}_0^{1/6}$ also provides a natural setting
for interpreting \eqref{NLS} in the sense of distributions.
Indeed, if $u\in C(I;\mathcal{X}_0^{1/6})^2$, then
$F(u)\in L^1_{\mathrm{loc}}(I;(L^1)^2)$,
so the nonlinearity makes sense as a distribution.
\end{remark}

\begin{lemma}\label{L:unique}
Unconditional uniqueness holds for \eqref{NLS}
in $\mathcal{X}_0^{1/6}$.
More precisely, if two solutions $u$ and $v$ to \eqref{NLS}
on an interval $I$ belong to $C(I;\mathcal{X}_0^{1/6})^2$
and coincide at some time in $I$, then $u=v$ on $I$.
\end{lemma}

\begin{proof}
Let $u$ and $v$ be such solutions, and choose $t_0\in I$
such that $u(t_0)=v(t_0)$.
Let $K\subset I$ be a compact interval containing $t_0$.
As shown above, we have
\[
    \|u\|_{L^4(K;(L^\infty)^2)}
    +\|v\|_{L^4(K;(L^\infty)^2)}
    <\infty.
\]
Set $z=u-v$.
Then
\[
    z(t)
    =-i\int_{t_0}^{t}
    U(t-s)\bigl(F(u(s))-F(v(s))\bigr)\,ds.
\]
For any interval $J\subset K$ containing $t_0$,
the Strichartz estimate gives
\begin{align*}
    \|z\|_{L^\infty(J;(L^2)^2)}
    &\lesssim
    \|F(u)-F(v)\|_{L^1(J;(L^2)^2)}
    \\
    &\lesssim
    |J|^{1/2}
    \bigl(
    \|u\|_{L^4(K;(L^\infty)^2)}^2
    +\|v\|_{L^4(K;(L^\infty)^2)}^2
    \bigr)
    \|z\|_{L^\infty(J;(L^2)^2)}.
\end{align*}
If $|J|$ is sufficiently small, then $u=v$ on $J$.
Repeating this argument from times at which the two solutions
already coincide, we obtain $u=v$ on $K$ in finitely many steps.
Since $K$ is arbitrary, we have $u=v$ on $I$.
\end{proof}

\section{The Initial value problem}


In this section, we prove Theorem \ref{thm1} for the initial 
value problem (\ref{NLS}). 
By the local existence result in the previous section,
sufficiently small initial data give a solution to (\ref{NLS}) on $[0,1]$.
We then consider the initial value problem at $t=1$
and construct a solution on $[1,\infty)$.
By the time-reversal symmetry
\begin{equation}\label{E:TRS}
u(t,x)\mapsto \overline{u(-t,x)},
\end{equation}
the same argument applies to negative times. In particular, an analogous asymptotic description holds as $t\to-\infty$.

Standard arguments for long-range scattering for nonlinear dispersive PDEs 
often rely
on the solution having the same $L^\infty$ decay rate
as the linear flow.
For the present system, however, solutions need not have
this decay rate.
We therefore use the method of Hayashi, Kaikina, and
Naumkin \cite{HKN}.
By gradually decreasing the radius of analyticity,
we prove global existence even when the decay is slower
than the linear rate.

\subsection{New variables and Notation}
We introduce new variables and some notation needed for the proof.
Recall that $\beta_0>\beta_\infty>0$
 in the present setting.
For $t\ge1$, we define the function space $Y_{\mathrm{I}}(t)$ by 
\begin{equation}
Y_{\mathrm{I}}(t)=\left\{\phi\in {{\mathcal S}}'(\R)
 ; \|\phi\|_{Y_{\mathrm{I}}(t)}=\|\F^{-1}E_{\mathrm{I}}(t)\widehat{\phi}\|_{L_x^2}<\infty\right\},\label{Y} 
\end{equation}
where
\begin{equation}
E_{\mathrm{I}}(t,\xi)=\langle \xi \rangle^{5/2}e^{\sigma_{\mathrm{I}}(t)|\xi |},\label{E}
\end{equation}
and 
\begin{equation}\label{E:defsI}
	\sigma_{\mathrm{I}}(t)=\beta_\infty+\delta_\beta+ \delta_\beta t^{-\gamma}
\end{equation}
with $\delta_\beta= \frac{|\beta_0-\beta_\infty|}3>0$ 
and 
\[
	\gamma:=\frac14.
\] 
The particular choice $\gamma=1/4$ is not essential, and any $\gamma$ satisfying $0<\gamma<1/2$ would work. We retain the notation $\gamma$ for this fixed value in order to make its role in the argument below more transparent.
Note that, for each fixed $t$, one has
\[
	\| \phi \|_{Y_\mathrm{I}(t)} \sim \| \phi \|_{\mathcal{H}_{\sigma_\mathrm{I}(t)}^{5/2}}
\]
with implicit constants independent of $t$.

We remark that $\sigma_{\mathrm{I}}(t)$ is monotone decreasing for $t\ge1$ and
hence
\[
	\beta_\infty < \beta_\infty + \delta_\beta = \lim_{t\to\infty} \sigma_{\mathrm{I}}(t)
	< \sigma_{\mathrm{I}}(1) = \beta_\infty + 2\delta_\beta < \beta_\infty + 3\delta_\beta = \beta_0.
\]

Applying Lemma~\ref{L:LWP} with $\beta=\beta_0$,
$t_0=0$, and $T=1$, we obtain the following corollary.
\begin{corollary}\label{C:0to1}
Let $\beta_0>0$ and
\[
	\phi_0=(\phi_{0,1},\phi_{0,2})\in L^2_{\beta_0}
	\times L^2_{\beta_0} = \mathcal{X}_{\beta_0}(0) \times \mathcal{X}_{\beta_0}(0),
\]
and define $\varepsilon$ as in Theorem \ref{thm1}.
There exists $\varepsilon_{\mathrm{loc}}=\varepsilon_{\mathrm{loc}}(\beta_0)>0$ such that if $\varepsilon\le \varepsilon_{\mathrm{loc}}$ then there exists a unique solution $u \in C([-1,1]; \mathcal{X}_{\beta_0} \times \mathcal{X}_{\beta_0})$ to \eqref{NLS} satisfying
\[
	\sup_{t\in[-1,1]} \| u(t) \|_{\mathcal{X}_{\beta_0} \times \mathcal{X}_{\beta_0}} \le C \varepsilon.
\]
\end{corollary}
In what follows, we regard
\[
    u(1)=(u_1(1),u_2(1))
    \in\mathcal{X}_{\beta_0}(1)\times\mathcal{X}_{\beta_0}(1)
\]
as the prescribed data and construct the solution to (\ref{NLS}) for $t\ge1$.
To this end, we make the following changes of variables.
We first introduce auxiliary unknown functions
\begin{equation}\label{E:defv}
v_j(t,\xi)
:=\bigl[D(t)^{-1}M(t)^{-1}u_j\bigl](t,\xi),\qquad j=1,2.
\end{equation}
Note that
\begin{equation}\label{E:v1bound}
    \|v_j(1)\|_{\mathcal{H}_{\beta_0}}
    \sim
    \|U(-1)u_j(1)\|_{L^2_{\beta_0}}
    =
    \|u_j(1)\|_{\mathcal{X}_{\beta_0}(1)}
\end{equation}
for $j=1,2$.
We easily see that if $(u_1,u_2)$ is a 
solution to (\ref{NLS}), then $(v_1,v_2)$ 
satisfies 
\begin{equation}
\left\{
\begin{aligned}
&i\partial_t v_1
+\frac{1}{2t^2}\partial_\xi^2 v_1
=-\frac1tv_1^2\overline{v_2},
\\
&i\partial_t v_2
+\frac{1}{2t^2}\partial_\xi^2 v_2
=-\frac1t\overline{v_1}v_2^2.
\end{aligned}
\right.
\label{NLSS}
\end{equation}
Let $g=g(t,\xi)$ be defined by
\begin{equation}
\left\{
\begin{aligned}
&\partial_t g
=-\frac1tv_1\overline{v_2},\\
&g(1,\xi)=0.
\end{aligned}
\right.
\label{E:defg}
\end{equation}
Note that $g$ is not necessarily real-valued.
Furthermore, we define 
\begin{equation}\label{E:defw}
\begin{aligned}
w_1(t,\xi)
&:=v_1(t,\xi)e^{ig(t,\xi)},\\
w_2(t,\xi)
&:=v_2(t,\xi)e^{\,i\overline{g(t,\xi)}}.
\end{aligned}
\end{equation}
Multiplying the first equation of (\ref{NLSS}) 
by $e^{ig}$ and the second equation of (\ref{NLSS}) 
by $e^{i\overline{g}}$, and using the identity $w_1 \overline{w_2}=v_1\overline{v_2}$, we obtain
\begin{equation}\label{E:wgeq}
\left\{
\begin{aligned}
&i\partial_t w_1
+\frac{1}{2t^2}\partial_\xi^2 w_1
=
\frac{i}{t^2}
\partial_\xi g
\partial_\xi w_1
+\frac{i}{2t^2}
\partial_\xi^2 gw_1
+\frac{1}{2t^2}
(\partial_\xi g)^2w_1,
\\
&i\partial_t w_2
+\frac{1}{2t^2}\partial_\xi^2 w_2
=\frac{i}{t^2}
\partial_\xi \overline g
\partial_\xi w_2
+\frac{i}{2t^2}
\partial_\xi^2 \overline gw_2
+\frac{1}{2t^2}
(\partial_\xi \overline g)^2w_2,\\
&\partial_t g = -\frac1t w_1\overline{w_2},\\
& w_j(1,\xi) = v_j(1,\xi), \qquad g(1,\xi)=0.
\end{aligned}
\right.
\end{equation}
Notice that, in the equations for $w_1$ and $w_2$,
all terms other than $\partial_t w_j$ have a factor $t^{-2}$.
We finally introduce
\begin{equation}\label{E:defh}
	h:= t^{-\gamma} \partial_\xi g(t,\xi),
\end{equation}
where $\gamma=1/4$ is the same constant used in the
definition of $\sigma_{\mathrm I}(t)$.
Thus, we obtain the system
\begin{equation}
\left\{
\begin{aligned}
&i\partial_t w_1
+\frac{1}{2t^2}\partial_\xi^2 w_1
=
i\,t^{\gamma-2}
 h\,\partial_\xi  w_1
+\frac{i}{2}t^{\gamma-2}
\partial_\xi h w_1
+\frac12 t^{2\gamma-2}
h^2\,w_1,
\\
&i\partial_t w_2
+\frac{1}{2t^2}\partial_\xi^2 w_2
=i\,t^{\gamma-2}
\overline{ h}\,
\partial_\xi w_2
+\frac{i}{2}t^{\gamma-2}
\partial_\xi\overline{h} w_2
+\frac12 t^{2\gamma-2}
\overline{h}^{\,2}\,
w_2,
\\
&
\partial_t h+\gamma t^{-1}h=
-t^{-\gamma-1}
\Bigl(
\partial_\xi w_1
\overline{ w_2}
+w_1\partial_\xi\overline{ w_2}
\Bigr)
,\\
&w_j(1,\xi)=v_j(1,\xi), \qquad h(1,\xi)=0.
\end{aligned}
\right.
\label{NLSSS}
\end{equation}
For $0<\gamma<1/2$, the powers of $t$ in all nonlinear
terms are strictly less than $-1$, as is the power in
the second-derivative terms in the equations for $w_1$
and $w_2$.
We therefore expect $w_1$ and $w_2$ to converge to limiting
profiles and $h$ to tend to zero as $t\to\infty$.

The main step in the proof is to solve \eqref{NLSSS}.
By Corollary~\ref{C:0to1}, the initial data
$w(1)=(w_1(1),w_2(1))$ are well-defined whenever
$\varepsilon\le\varepsilon_{\mathrm{loc}}$ and satisfy
\begin{equation}\label{E:wdataest}
    \sum_{j=1}^2\|w_j(1)\|_{\mathcal{H}_{\beta_0}}
    =
    \sum_{j=1}^2\|v_j(1)\|_{\mathcal{H}_{\beta_0}}
    \le C\varepsilon.
\end{equation}

Finally, we verify that a solution $(w_1,w_2,h)$
to \eqref{NLSSS} determines a solution $(u_1,u_2)$
to the original system.
Given $(w_1,w_2)$, define $g$ by
\[
    g(t)=-\int_1^t\frac1\tau
    w_1(\tau)\overline{w_2(\tau)}\,d\tau.
\]
Then
\[
    \partial_t(\partial_\xi g)
    =\partial_t(t^\gamma h),
    \qquad
    \partial_\xi g(1)=h(1)=0.
\]
Hence $\partial_\xi g(t)=t^\gamma h(t)$, and it follows
that $(w_1,w_2,g)$ satisfies \eqref{E:wgeq}.
Define $(v_1,v_2)$ by inverting \eqref{E:defw}.
Since $v_1\overline{v_2}=w_1\overline{w_2}$,
we see that $(v_1,v_2)$ solves \eqref{NLSS}.
Finally, define $(u_1,u_2)$ by inverting \eqref{E:defv}.
Then $(u_1,u_2)$ solves \eqref{NLS}.

%
%

\subsection{Global existence}
We solve \eqref{NLSSS} for $(w_1,w_2,h)$
by the Banach fixed point theorem.
To handle the loss of derivatives, we follow the method
of Hayashi, Kaikina, and Naumkin \cite{HKN},
using energy estimates with a decreasing radius of analyticity.
For convenience in the asymptotic analysis below,
we state the result in terms of the solution
$(w_1,w_2,g)$ to \eqref{E:wgeq}.

\begin{proposition}\label{prop1} 
Let $\beta_0>\beta_\infty>0$. Let $\varepsilon_{\mathrm{loc}}=\varepsilon_{\mathrm{loc}}(\beta_0)>0$ be the number given by Corollary~\ref{C:0to1}.
There exists $\varepsilon_{\mathrm{glob}}=\varepsilon_{\mathrm{glob}}(\beta_0,\beta_\infty)\in (0,\varepsilon_{\mathrm{loc}}]$ such that if $\varepsilon \le \varepsilon_{\mathrm{glob}}$
then there exists a unique global solution 
$$(w_1,w_2,g)\in C([1,\infty);{{\mathcal H}}_{\beta_\infty+\delta_{\beta}}^{5/2})^2
\times C([1,\infty);\mathcal{H}^{5/2}_{\beta_\infty+\delta_{\beta}})$$ to \eqref{E:wgeq} 
satisfying 
\begin{equation}
\sum_{j=1}^2
\|w_j\|_{\mathcal{H}_{\sigma_\mathrm{I}(t)}^{5/2}}
\lesssim\varepsilon,
\qquad
\|g\|_{\mathcal{H}_{\sigma_\mathrm{I}(t)}^{5/2}}
\lesssim\varepsilon^2 \log t,\label{w}
\end{equation}
for all $t\ge1$, where $\sigma_{\mathrm I}(t)$ and $\delta_\beta$
are defined as in \eqref{E:defsI}.
\end{proposition}

\begin{proof}[Proof of Proposition \ref{prop1}] 
We first note that we have
\begin{equation}\label{E:v1est}
\sum_{j=1}^{2}
\bigl\|w_j(1)
\bigr\|_{Y_{\mathrm{I}}(1)}
\lesssim
\sum_{j=1}^{2}
\bigl\|w_j(1)
\bigr\|_{\mathcal{H}_{\sigma_{\mathrm{I}}(1)}^{5/2}}
\lesssim  \sum_{j=1}^{2}
\bigl\|w_j(1)
\bigr\|_{\mathcal{H}_{\beta_0}} \lesssim \varepsilon
\end{equation}
for $\varepsilon \le \varepsilon_{\mathrm{loc}}$, thanks to \eqref{E:wdataest}.

We will solve \eqref{NLSSS}.
For $\rho>0$, we define the function space
\begin{equation*}
Z_\rho
:=
\bigl\{
(w_1,w_2,h)\in 
C([1,\infty);L^2)^3
; \left\|(w_1,w_2,h)\right\|_{Z}\le \rho\bigl\},
\end{equation*}
where
\begin{align*}
\lefteqn{\left\|(w_1,w_2,h)\right\|_Z^2}\\
&:=
\sup_{t\ge1}
\Biggl\{
\sum_{j=1}^{2}
\left(\bigl\|
w_j(t)
\bigr\|_{Y_{\mathrm{I}}}^2
+\int_{1}^{t}
|\sigma_{\mathrm{I}}'(\tau)|
\,
\bigl\|
|\partial_\xi|^{\frac12}
w_j(\tau)
\bigr\|_{Y_{\mathrm{I}}}^2
d\tau\right)\\
&\qquad
+
\bigl\|
h(t)
\bigr\|_{Y_{\mathrm{I}}}^2
+
2\int_{1}^{t}
|\sigma_{\mathrm{I}}'(\tau)|
\,\bigl\||\partial_\xi|^{\frac12}
h(\tau)
\bigr\|_{Y_{\mathrm{I}}}^2d\tau
\Biggr\}.
\end{align*}
Furthermore, we define the map ${{\mathcal A}}$ by 
\[
(w_1,w_2,h)
:={{\mathcal A}}(\widetilde w_1,\widetilde w_2,\widetilde h),
\qquad(\widetilde w_1,\widetilde w_2,\widetilde h)
\in Z_\rho,
\]
where $(w_1,w_2,h)$ is defined as a solution to the linearized problem 
associated with (\ref{NLSSS}):
\begin{equation}
\label{LM}
\left\{
\begin{aligned}
&i\partial_t w_1
+\frac{1}{2t^2}\partial_\xi^2 w_1
=
i\,t^{\gamma-2}
\widetilde h\,\partial_\xi \widetilde w_1
+\frac{i}{2}t^{\gamma-2}
\partial_\xi\widetilde h\widetilde w_1
+\frac12 t^{2\gamma-2}
\widetilde h^2\,\widetilde w_1,\\
&i\partial_t w_2
+\frac{1}{2t^2}\partial_\xi^2 w_2
=
i\,t^{\gamma-2}
\overline{\widetilde h}\,
\partial_\xi \widetilde w_2
+\frac{i}{2}t^{\gamma-2}
\partial_\xi\overline{\widetilde h}
\widetilde w_2
+\frac12 t^{2\gamma-2}
\overline{\widetilde h}^{\,2}\,
\widetilde w_2,\\
&\partial_t h
+\gamma t^{-1}h=-t^{-\gamma-1}
\Bigl(
\partial_\xi\widetilde w_1
\overline{\widetilde w_2}
+\widetilde w_1
\partial_\xi\overline{\widetilde w_2}
\Bigr)
.
\end{aligned}
\right.
\end{equation}
We impose the initial conditions
\[
    w_j(1)=v_j(1),\qquad j=1,2,
    \qquad h(1)=0.
\]
Recall that we take $\gamma=1/4$ for the definition \eqref{E:defh} of $h$ to be the same constant as that used in the definition of $\sigma_{\mathrm I}(t)$.
This choice allows the time weight $t^{-\gamma-1}$ arising in the equation for $h$ to match the order of $|\sigma_{\mathrm I}'(t)|$.

We will show that there exists $\delta_0>0$ such that,
if
\[
    \delta:=
    \sum_{j=1}^2\|w_j(1)\|_{Y_{\mathrm I}(1)}
\]
satisfies $\delta\le\delta_0$, then $\mathcal A$
is a contraction mapping from $Z_{2\delta}$ to itself.
The Banach fixed point theorem then gives a unique solution
$(w_1,w_2,h)\in Z_{2\delta}$ to \eqref{NLSSS}.


Applying the Fourier transform to the first equation 
of (\ref{LM}), multiplying by $E_{\mathrm{I}}^2\overline{{{\mathcal F}}w_1}$ 
where $E_{\mathrm{I}}$ is given by (\ref{E}), 
taking the imaginary part of the resultant equation, and using the unitary property of $\mathcal{F}^{-1}$,
we have 
\begin{align}
\lefteqn{\frac12
\frac{d}{dt}
\|w_1\|_{Y_{\mathrm{I}}(t)}^2
+
|\sigma_{\mathrm{I}}'(t)|
\,
\||\partial_\xi|^{\frac12} w_1\|_{Y_{\mathrm{I}}(t)}^2}
\qquad\qquad\qquad\qquad\label{13}\\
&=
\Im
\int_{\mathbb R}
E_{\mathrm{I}}\mathcal F\widetilde G_1
\,
E_{\mathrm{I}}\overline{\mathcal Fw_1}
\,d\eta,
\nonumber
\end{align}
where
\[
\widetilde G_1
=i\,t^{\gamma-2}
\widetilde h\,\partial_\xi \widetilde w_1
+\frac{i}{2}t^{\gamma-2}
\partial_\xi\widetilde h\widetilde w_1
+\frac12 t^{2\gamma-2}
\widetilde h^2\,\widetilde w_1.
\]
In a similar way, we have
\begin{equation}\label{14}
\frac12
\frac{d}{dt}
\|w_2(t)\|_{Y_{\mathrm{I}}(t)}^2
+
|\sigma_{\mathrm{I}}'(t)|
\,
\||\partial_\xi|^{\frac12}w_2\|_{Y_{\mathrm{I}}(t)}^2
=
\Im \int_{\mathbb R}
E_{\mathrm{I}}\mathcal F\widetilde G_2
\,
E_{\mathrm{I}}\overline{\mathcal Fw_2}
\,d\eta
\end{equation}
and
\begin{equation}\label{15}
\frac12
\frac{d}{dt}
\|h\|_{Y_{\mathrm{I}}(t)}^2
+
|\sigma_{\mathrm{I}}'(t)|
\,
\||\partial_\xi|^{\frac12}h\|_{Y_{\mathrm{I}}(t)}^2=
\Re \int_{\mathbb R}
E_{\mathrm{I}}\mathcal F\widetilde G_3
\,
E_{\mathrm{I}}\overline{\mathcal Fh}
\,d\eta
-\gamma t^{-1}\|h\|_{Y_{\mathrm{I}}(t)}^2,
\end{equation}
where
\begin{align*}
\widetilde G_2
&=
i\,t^{\gamma-2}
\overline{\widetilde h}\,
\partial_\xi \widetilde w_2
+\frac{i}{2}t^{\gamma-2}
\partial_\xi\overline{\widetilde h}
\widetilde w_2
+\frac12 t^{2\gamma-2}
\overline{\widetilde h}^{\,2}\,
\widetilde w_2,\\
\widetilde G_3
&=
-t^{-\gamma-1}
\Bigl(
\partial_\xi\widetilde w_1
\overline{\widetilde w_2}
+\widetilde w_1
\partial_\xi\overline{\widetilde w_2}
\Bigr).
\end{align*}
By an argument similar to that in \cite[pp.~659--660]{HKN},
we obtain
\begin{align}
\label{16}\lefteqn{(\text{R.H.S.\ of}\ (\ref{13}))}\\
&\le C\delta t^{\gamma-2}
\left(
\||\partial_\xi|^{\frac12}w_1\|_{Y_{\mathrm{I}}(t)}^2
+
\||\partial_\xi|^{\frac12}\widetilde{w}_1\|_{Y_{\mathrm{I}}(t)}^2
+
\||\partial_\xi|^{\frac12}\widetilde{h}\|_{Y_{\mathrm{I}}(t)}^2
\right)\nonumber\\
&\quad +C\delta^3 t^{\gamma-2}+C\delta^4 t^{2\gamma-2},\nonumber\\
\label{17}\lefteqn{(\text{R.H.S.\ of}\ (\ref{14}))}\\
&\le C\delta t^{\gamma-2}
\left(
\||\partial_\xi|^{\frac12}w_2\|_{Y_{\mathrm{I}}(t)}^2
+
\||\partial_\xi|^{\frac12}\widetilde{w}_2\|_{Y_{\mathrm{I}}(t)}^2
+
\||\partial_\xi|^{\frac12}\widetilde{h}\|_{Y_{\mathrm{I}}(t)}^2
\right)\nonumber\\
&\quad +C\delta^3 t^{\gamma-2}+C\delta^4 t^{2\gamma-2},\nonumber\\
\label{18}
\lefteqn{(\text{R.H.S.\ of}\ (\ref{15}))}\\
&\le C\delta t^{-\gamma-1}
\left(
\||\partial_\xi|^{\frac12}h\|_{Y_{\mathrm{I}}(t)}^2
+
\sum_{j=1}^2\||\partial_\xi|^{\frac12}\widetilde{w_j}\|_{Y_{\mathrm{I}}(t)}^2
\right)
 +C\delta^3 t^{-\gamma-1}.\nonumber
\end{align}
Define $K(t)$ by 
\[
K(t)^2=
\sum_{j=1}^2
\|w_j(t)\|_{Y_{\mathrm{I}}(t)}^2
+\|h(t)\|_{Y_{\mathrm{I}}(t)}^2.
\]
Since $h(1)=0$, we have $K(1)^2\le\delta^2$.
The estimates \eqref{16}--\eqref{18} are first derived
on an interval $[1,T]$ on which $K(t)\le2\delta$.
As shown below, \eqref{J11} gives $K(t)^2\le2\delta^2$
if $\delta_0$ is sufficiently small.
This improves the assumed bound, so a standard continuity
argument extends the estimates to all $t\ge1$.
Then by (\ref{13}), (\ref{14}), (\ref{15}), 
(\ref{16}), (\ref{17}), and (\ref{18}), we obtain 
\begin{align*}
\lefteqn{\frac{d}{dt}K(t)^2
+
2|\sigma_{\mathrm{I}}'(t)|
\left(
\sum_{j=1}^{2}
\||\partial_\xi|^{\frac12}w_j\|_{Y_{\mathrm{I}}(t)}^2
+
\||\partial_\xi|^{\frac12}h\|_{Y_{\mathrm{I}}(t)}^2
\right)}\quad\\
&\le
C\delta|\sigma_{\mathrm{I}}'(t)|
\left(
\sum_{j=1}^{2}
\||\partial_\xi|^{\frac12}w_j\|_{Y_{\mathrm{I}}(t)}^2
+
\||\partial_\xi|^{\frac12}h\|_{Y_{\mathrm{I}}(t)}^2
\right)\\
&\quad +C\delta|\sigma_{\mathrm{I}}'(t)|
\left(
\sum_{j=1}^{2}
\||\partial_\xi|^{\frac12}\widetilde w_j\|_{Y_{\mathrm{I}}(t)}^2
+
\||\partial_\xi|^{\frac12}\widetilde h\|_{Y_{\mathrm{I}}(t)}^2
\right)\\
&\quad +C\delta^3 t^{-\gamma-1}
+C\delta^4 t^{2\gamma-2}.
\end{align*}
Thus, if $\delta_0$ satisfies $C\delta_0\le1$, then 
\begin{align*}
\lefteqn{\frac{d}{dt}K(t)^2
+
|\sigma_{\mathrm{I}}'(t)|
\left(
\sum_{j=1}^{2}
\||\partial_\xi|^{\frac12}w_j\|_{Y_{\mathrm{I}}(t)}^2
+
\||\partial_\xi|^{\frac12}h\|_{Y_{\mathrm{I}}(t)}^2
\right)}\quad\\
&\le
C\delta|\sigma_{\mathrm{I}}'(t)|
\left(
\sum_{j=1}^{2}
\||\partial_\xi|^{\frac12}\widetilde w_j\|_{Y_{\mathrm{I}}(t)}^2
+
\||\partial_\xi|^{\frac12}\widetilde h\|_{Y_{\mathrm{I}}(t)}^2
\right)\\
&\quad +C\delta^3 t^{-\gamma-1}
+C\delta^4 t^{2\gamma-2}.
\end{align*}
Let $t\ge1$ be arbitrary. Integrating the above inequality over $[1,t]$, 
we have 
\begin{align}
\label{J11}
\lefteqn{K(t)^2
+
\int_1^t
|\sigma_{\mathrm{I}}'(\tau)|
\left(
\sum_{j=1}^{2}
\||\partial_\xi|^{\frac12}w_j(\tau)\|_{Y_{\mathrm{I}}(\tau)}^2
+\||\partial_\xi|^{\frac12}h(\tau)\|_{Y_{\mathrm{I}}(\tau)}^2
\right)
\,d\tau}\\
&\le
K(1)^2
+C\delta
\int_1^t|\sigma_{\mathrm{I}}'(\tau)|
\left(
\sum_{j=1}^{2}
\||\partial_\xi|^{\frac12}\widetilde w_j(\tau)\|_{Y_{\mathrm{I}}(\tau)}^2
+
\||\partial_\xi|^{\frac12}\widetilde h(\tau)\|_{Y_{\mathrm{I}}(\tau)}^2
\right)
d\tau\nonumber\\
&\quad +
C\delta^3\int_1^t\tau^{-\gamma-1}\,d\tau
+C\delta^4\int_1^t\tau^{2\gamma-2}\,d\tau\nonumber\\
&\le
\delta^2+C\delta^3+C\delta^4.\nonumber
\end{align}
If we choose $\delta_0>0$ so that
$C\delta_0+C\delta_0^2 \le 1$, 
then by (\ref{J11}), we have for any $t\ge1$,
\begin{equation*}
K(t)^2
+
\int_1^t
|\sigma_{\mathrm{I}}'(\tau)|
\left(
\sum_{j=1}^{2}
\||\partial_\xi|^{\frac12}w_j\|_{Y_{\mathrm{I}}(\tau)}^2
+2\||\partial_\xi|^{\frac12}h\|_{Y_{\mathrm{I}}(\tau)}^2
\right)\,d\tau
\le 4\delta^2. 
\end{equation*}
Hence we have $(w_1,w_2,h)\in Z_{2\delta}$,
which proves that ${{\mathcal A}}$ is a map from $Z_{2\delta}$ to itself. 

A similar argument shows that $\mathcal A$ is a contraction
on $Z_{2\delta}$ if $\delta_0>0$ is sufficiently small.

By \eqref{E:v1est}, we can choose
$\varepsilon_{\mathrm{glob}}\in(0,\varepsilon_{\mathrm{loc}}]$
such that $\varepsilon\le\varepsilon_{\mathrm{glob}}$
implies $\delta\le\delta_0$.
The Banach fixed point theorem then gives a unique solution
$(w_1,w_2,h)\in Z_{2\delta}$ to \eqref{NLSSS}, with
\[
    \|(w_1,w_2,h)\|_Z\lesssim\varepsilon.
\]
We now define
\[
    g(t)=-\int_1^t\frac1\tau
    w_1(\tau)\overline{w_2(\tau)}\,d\tau.
\]
Then, as shown at the end of the previous subsection,
$(w_1,w_2,g)$ is a solution to \eqref{E:wgeq}.

To complete the proof, we estimate $g$.
Since $\mathcal{H}_{\sigma_{\mathrm I}(t)}^{5/2}$
is an algebra for each $t\ge1$
and $\sigma_{\mathrm I}(t)$ is decreasing, we obtain
\begin{align*}
    \|g(t)\|_{\mathcal{H}_{\sigma_{\mathrm I}(t)}^{5/2}}
    &\lesssim
    \int_1^t\frac1\tau
    \|w_1(\tau)\overline{w_2(\tau)}\|
    _{\mathcal{H}_{\sigma_{\mathrm I}(t)}^{5/2}}\,d\tau
    \\
    &\le
    \int_1^t\frac1\tau
    \|w_1(\tau)\overline{w_2(\tau)}\|
    _{\mathcal{H}_{\sigma_{\mathrm I}(\tau)}^{5/2}}\,d\tau
    \\
    &\lesssim
    \varepsilon^2\int_1^t\frac1\tau\,d\tau
    =\varepsilon^2\log t
\end{align*}
for each $t\ge1$.
This completes the proof of Proposition \ref{prop1}.
\end{proof}

\subsection{Asymptotic behavior}

We complete the proof of Theorem \ref{thm1} by studying the asymptotic behavior.
We first prove the following lemma.

\begin{lemma}\label{L:composite}
Suppose that $A$ is a Banach algebra of complex-valued functions,
and let $C>0$ satisfy
\[
    \|fg\|_A\le C\|f\|_A\|g\|_A
\]
for all $f,g\in A$.
Then we have
\[
	\|e^g-1\|_A \le C^{-1} (e^{C\|g\|_A}-1) \le \|g\|_A e^{C\|g\|_A}
\]
and
\[
	\| f e^{g} \|_A \le \|f\|_A e^{C\|g\|_A}
\]
for any $f,g \in A$.
\end{lemma}
\begin{proof}
By completeness of $A$ and the algebra inequality,
the power series for $e^g-1$ converges in $A$, and
\[
    \|e^g-1\|_A
    \le \sum_{k=1}^\infty\frac1{k!}\|g^k\|_A
    \le \sum_{k=1}^\infty\frac1{k!}C^{k-1}\|g\|_A^k
    =C^{-1}\bigl(e^{C\|g\|_A}-1\bigr).
\]
Hence,
\[
	\| f e^{g} \|_A \le \| f \|_A + \| f (e^{g}-1) \|_A
	\le \| f \|_A (1+ C\| e^{g}-1 \|_A)
	\le \| f \|_A e^{C\|g\|_A}
\]
as desired.
The second inequality in the first estimate follows from
\[
	\sum_{k=1}^\infty \frac1{k!} C^{k-1}\|g \|_A^k
	\le \|g\|_A \sum_{k=1}^\infty \frac1{(k-1)!} C^{k-1}\|g \|_A^{k-1}
	= \|g\|_A e^{C\|g\|_A}.
\]
\end{proof}

\begin{proof}[Proof of Theorem \ref{thm1}] 
We let
\[
	\varepsilon_0 := \varepsilon_{\mathrm{glob}},
\]
where $\varepsilon_{\mathrm{glob}}$ is the number given in Proposition \ref{prop1}.
Suppose that $\varepsilon\le\varepsilon_0$.
By Corollary \ref{C:0to1}, Proposition \ref{prop1},
and the time-reversal symmetry \eqref{E:TRS},
we obtain a global solution
\[
    u=(u_1,u_2)\in C(\R;\mathcal{X}_{\beta_\infty})^2
\]
such that
\[
    u|_{[-1,1]}\in C([-1,1];\mathcal{X}_{\beta_0})^2.
\]
Uniqueness follows from Lemma \ref{L:unique}.
The estimate \eqref{E:thm1bound0} follows from
Corollary \ref{C:0to1} and \eqref{E:uvbridge}.

Next, we prove the bound \eqref{E:thm1bound} for $t\ge1$. 
Note that the corresponding $(w_1,w_2,g)$ solves \eqref{E:wgeq} and satisfies
\[
	\sup_{t\ge 1} \sum_{j=1}^2 \|w_j(t)\|_{\mathcal{H}_{\beta_\infty+\delta_\beta}}
	\lesssim \varepsilon
\]
and
\[
	\|g(t)\|_{\mathcal{H}_{\beta_\infty+\delta_{\beta}}}
	\lesssim \varepsilon^2 \log t
\]
for $t\ge1$.
Since $\mathcal{H}_{\beta_\infty}^1$ is an algebra,
Lemma \ref{L:composite} and the identities (\ref{E:defw})
give
\[
    \|v_j(t)\|_{\mathcal{H}_{\beta_\infty}^1}
    \lesssim
    \|w_j(t)\|_{\mathcal{H}_{\beta_\infty}^1}
    \exp\bigl(C\|g(t)\|_{\mathcal{H}_{\beta_\infty}^1}\bigr)
    \lesssim \varepsilon t^{C\varepsilon^2}
\]
for $j=1,2$.
This proves \eqref{E:thm1bound}.

We now prove the asymptotic estimate \eqref{E:mainasymp} for $t\ge2$.
The corresponding estimates \eqref{E:mainasymp2} for negative times follow
from the time-reversal symmetry \eqref{E:TRS}. 
Using the first equation of \eqref{E:wgeq},
the algebra property of $\mathcal{H}_{\beta_\infty}^1$,
and the bounds on $w_1$ and $g$, we obtain
\begin{align*}
	\| \partial_t w_1 \|_{\mathcal{H}_{\beta_\infty}^1}
	&\lesssim t^{-2}  \| w_1 \|_{\mathcal{H}_{\beta_\infty}^3}
	+ t^{-2} \| g \|_{\mathcal{H}_{\beta_\infty}^2} \| w_1 \|_{\mathcal{H}_{\beta_\infty}^2} \\
	&\quad + t^{-2}  \| g \|_{\mathcal{H}_{\beta_\infty}^3} \| w_1 \|_{\mathcal{H}_{\beta_\infty}^1} + t^{-2} \| g \|_{\mathcal{H}_{\beta_\infty}^2}^2 \| w_1 \|_{\mathcal{H}_{\beta_\infty}^1} \\
	&\lesssim_{\delta_{\beta}} t^{-2}  \| w_1 \|_{\mathcal{H}_{\beta_\infty+\delta_\beta}}
	+ t^{-2} \| g \|_{\mathcal{H}_{\beta_\infty+\delta_\beta}} \| w_1 \|_{\mathcal{H}_{\beta_\infty+\delta_\beta}} \\
	&\quad  + t^{-2} \| g \|_{\mathcal{H}_{\beta_\infty+\delta_\beta}}^2 \| w_1 \|_{\mathcal{H}_{\beta_\infty+\delta_\beta}} \\
	&\lesssim \varepsilon t^{-2}( 1 + \varepsilon^4 (\log t)^2 ).
\end{align*}
Since this bound is integrable over $[1,\infty)$, the limit
\[
    w_{1,\infty}:=\lim_{t\to\infty}w_1(t)
\]
exists in $\mathcal{H}_{\beta_\infty}^1$.
Moreover,
\[
	\| w_1(t)-w_{1,\infty}  \|_{\mathcal{H}_{\beta_\infty}^1} = O(\varepsilon t^{-1}(\log t)^3)
\]
as $t\to \infty$.
The same conclusion holds true for $w_2$; the limit
\[
	w_{2,\infty} := \lim_{t\to\infty} w_2(t)
\]
exists in $\mathcal{H}_{\beta_\infty}^1$ and 
\[
	\| w_2(t)-w_{2,\infty} \|_{\mathcal{H}_{\beta_\infty}^1} = O(\varepsilon t^{-1}(\log t)^3)
\]
as $t\to \infty$.

Let us turn to the asymptotic behavior of $g$. 
Since $\mathcal{H}_{\beta_\infty}^1$ is an algebra, we have
\[
	\| w_1(t)\overline{w_{2}(t)} - w_{1,\infty}\overline{w_{2,\infty}}  
	\|_{\mathcal{H}_{\beta_\infty}^1} = O(\varepsilon^2 t^{-1}(\log t)^3).
\]
We define
\[
    g_\infty
    :=
    -\int_1^\infty\frac1{\tau}
    \left(
        w_1(\tau)\overline{w_2(\tau)}
        -w_{1,\infty}\overline{w_{2,\infty}}
    \right)\,d\tau
\]
and
\[
    \zeta(t)
    :=
    \int_t^\infty\frac1{\tau}
    \left(
        w_1(\tau)\overline{w_2(\tau)}
        -w_{1,\infty}\overline{w_{2,\infty}}
    \right)\,d\tau.
\]
The estimates above show that these integrals converge
in $\mathcal{H}_{\beta_\infty}^1$ and that
\[
    \|g_\infty\|_{\mathcal{H}_{\beta_\infty}^1}
    \lesssim\varepsilon^2,
    \qquad
    \|\zeta(t)\|_{\mathcal{H}_{\beta_\infty}^1}
    \lesssim\varepsilon^2t^{-1}(\log t)^4
\]
for $t\ge2$.
The third equation of \eqref{E:wgeq} therefore gives
\[
    g(t)
    =
    -w_{1,\infty}\overline{w_{2,\infty}}\log t
    +g_\infty+\zeta(t).
\]

We now define the asymptotic states by
\[
    \phi_{+,1}
    :=
    \mathcal F^{-1}
    \left[w_{1,\infty}e^{-ig_\infty}\right],
    \qquad
    \phi_{+,2}
    :=
    \mathcal F^{-1}
    \left[w_{2,\infty}e^{-i\overline{g_\infty}}\right].
\]
By Lemma \ref{L:composite}, we have
\[
    \widehat{\phi}_{+,1},\widehat{\phi}_{+,2}
    \in\mathcal{H}_{\beta_\infty}^1,
    \qquad
    \sum_{j=1}^2
    \|\widehat{\phi}_{+,j}\|_{\mathcal{H}_{\beta_\infty}^1}
    \lesssim\varepsilon.
\]
In particular, $\phi_{+,1},\phi_{+,2}\in L^2_{\beta_\infty}$.
Note that
\[
    w_{1,\infty}\overline{w_{2,\infty}}
    =
    \widehat{\phi}_{+,1}\,
    \overline{\widehat{\phi}_{+,2}}.
\]
We can now write by recalling (\ref{E:defw})
\begin{align*}
    v_1(t)
    &=w_1(t)e^{-ig(t)}
    \\
    &=
    \widehat{\phi}_{+,1}
    e^{iw_{1,\infty}\overline{w_{2,\infty}}\log t}
    \\
    &\quad+
    \widehat{\phi}_{+,1}
    e^{iw_{1,\infty}\overline{w_{2,\infty}}\log t}
    \bigl(e^{-i\zeta(t)}-1\bigr)
    \\
    &\quad+
    \bigl(w_1(t)-w_{1,\infty}\bigr)e^{-ig(t)}.
\end{align*}
Since $\mathcal{H}_{\beta_\infty}^1$ is an algebra,
Lemma \ref{L:composite} gives
\begin{align*}
    &\left\|
        \widehat{\phi}_{+,1}
        e^{iw_{1,\infty}\overline{w_{2,\infty}}\log t}
        \bigl(e^{-i\zeta(t)}-1\bigr)
    \right\|_{\mathcal{H}_{\beta_\infty}^1}
    \\
    &\quad\lesssim
    \|\widehat{\phi}_{+,1}\|_{\mathcal{H}_{\beta_\infty}^1}
    \exp\left(
        C\|w_{1,\infty}\|_{\mathcal{H}_{\beta_\infty}^1}
        \|w_{2,\infty}\|_{\mathcal{H}_{\beta_\infty}^1}
        \log t
    \right)
    \|\zeta(t)\|_{\mathcal{H}_{\beta_\infty}^1}
    e^{C\|\zeta(t)\|_{\mathcal{H}_{\beta_\infty}^1}}
    \\
    &\quad\lesssim
    \varepsilon^3t^{-1+C\varepsilon^2}(\log t)^4
    \lesssim
    \varepsilon t^{-1+(C+1)\varepsilon^2}(\log t)^3
\end{align*}
for $t\ge2$.
Similarly,
\begin{align*}
    \|(w_1(t)-w_{1,\infty})e^{-ig(t)}\|
    _{\mathcal{H}_{\beta_\infty}^1}
    &\lesssim
    \|w_1(t)-w_{1,\infty}\|_{\mathcal{H}_{\beta_\infty}^1}
    \exp\bigl(C\|g(t)\|_{\mathcal{H}_{\beta_\infty}^1}\bigr)
    \\
    &\lesssim
    \varepsilon t^{-1+C\varepsilon^2}(\log t)^3
\end{align*}
for $t\ge2$.
Combining these estimates and increasing $C$ if necessary,
we obtain
\begin{equation}\label{E:thm1pfgoal1}
    \left\|
        v_1(t)
        -\widehat{\phi}_{+,1}
        e^{i\widehat{\phi}_{+,1}
        \overline{\widehat{\phi}_{+,2}}\log t}
    \right\|_{\mathcal{H}_{\beta_\infty}^1}
    \lesssim
    \varepsilon t^{-1+C\varepsilon^2}(\log t)^3
\end{equation}
for $t\ge2$.
A similar argument gives
\begin{equation}\label{E:thm1pfgoal2}
    \left\|
        v_2(t)
        -\widehat{\phi}_{+,2}
        e^{i\overline{\widehat{\phi}_{+,1}}
        \widehat{\phi}_{+,2}\log t}
    \right\|_{\mathcal{H}_{\beta_\infty}^1}
    \lesssim
    \varepsilon t^{-1+C\varepsilon^2}(\log t)^3
\end{equation}
for $t\ge2$.
By \eqref{E:defv}, \eqref{E:defuap}, and the embedding
$\mathcal{H}_{\beta_\infty}^1\hookrightarrow
\mathcal{H}_{\beta_\infty}$,
estimates \eqref{E:thm1pfgoal1}, \eqref{E:thm1pfgoal2} 
imply \eqref{E:mainasymp}.
\end{proof}

%
%

\section{The final value problem}

%
%

In this section, we prove Theorem \ref{thm2} for 
the final value problem (\ref{FVP}). 

\subsection{Setup}

Given
$\phi_+=(\phi_{+,1},\phi_{+,2})
\in L^2_{\beta_\infty}\times L^2_{\beta_\infty}$,
we introduce the following unknown functions for $t>0$:
\[
r_1(t)
:=v_1(t)e^{-i\Phi\log t}-\widehat{\phi}_{+,1},
\qquad
r_2(t)
:=v_2(t)e^{-i\overline{\Phi}\log t}
-\widehat{\phi}_{+,2},
\]
or equivalently
\[
	v_1(t)=e^{i\Phi \log t}(\widehat\phi_{+,1}+r_1(t)),\qquad 
	v_2(t)=e^{i\overline{\Phi} \log t}(\widehat\phi_{+,2}+r_2(t)),
\]
where
\begin{equation*}
v_j(t)
=D(t)^{-1}M(t)^{-1}u_j(t)
\end{equation*}
and
\[
\Phi=\widehat{\phi}_{+,1}\,
\overline{\widehat{\phi}_{+,2}}.
\]
Note that one has $\Phi \in \mathcal{H}_{\beta}^k$ for all $k\ge0$ and $\beta \in [0,\beta_\infty)$. 

We now derive the equations for $(r_1,r_2)$.
Recall that $(u_1,u_2)$ satisfies the differential equations
in \eqref{NLS} if and only if $(v_1,v_2)$ satisfies
\eqref{NLSS}. We have
\begin{align*}
i\partial_t r_1
&=(i\partial_t v_1+t^{-1}v_1\Phi)e^{-i\Phi\log t}\\
&=-\frac{1}{2t^2}e^{-i\Phi\log t}\partial_\xi^2v_1\\
&\quad
-\frac1t(\widehat{\phi}_{+,1}+r_1)
\Bigl(
(\widehat{\phi}_{+,1}+r_1)
\overline{(\widehat{\phi}_{+,2}+r_2)}
-\widehat{\phi}_{+,1}\overline{\widehat{\phi}_{+,2}}
\Bigr),
\end{align*}
and
\begin{align*}
	e^{-i\Phi \log t}\partial_\xi^2 v_1 &= 
	\partial_\xi^2 r_1 
	+ 2i (\log t)\partial_\xi \Phi  \partial_\xi r_1  + i (\log t)(\partial_\xi^2 \Phi )  r_1  - (\log t)^2(\partial_\xi \Phi)^2  r_1 \\
	&\quad + e^{-i\Phi \log t}\partial_\xi^2 (e^{i\Phi \log t}\widehat\phi_{+,1}).
\end{align*}
The same calculation applies to the second component.
Thus, we obtain
\begin{equation}
\begin{aligned}
\lefteqn{i\partial_t r_1
+\frac{1}{2t^2}\partial_\xi^2 r_1}\qquad\\
=&
-\frac{1}{t}
\Bigl\{
r_1^{\,2}\overline{r_2}
+\Bigl(
\overline{\widehat{\phi}_{+,2}}\,r_1^{\,2}
+
2\widehat{\phi}_{+,1}r_1\overline{r_2}\Bigl)
+
\Bigl(\widehat{\phi}_{+,1}\overline{\widehat{\phi}_{+,2}}\,r_1
+
\widehat{\phi}_{+,1}^{\,2}\overline{r_2}
\Bigr)
\Bigr\}
\\
&-i\frac{\log t}{2t^2}
\Bigl\{
2(\partial_\xi\Phi)
(\partial_\xi r_1)
+
(\partial_\xi^2 \Phi)
r_1
\Bigr\}
+
\frac{(\log t)^2}{2t^2}
(\partial_\xi \Phi)^{2}
r_1+ \frac1{2t^2}R_1(t),
\end{aligned}
\label{4.3}
\end{equation}
\begin{equation}
\begin{aligned}
\lefteqn{i\partial_t r_2
+\frac{1}{2t^2}\partial_\xi^2 r_2}\qquad\\
=&
-\frac{1}{t}
\Bigl\{
\overline{r_1}r_2^{\,2}
+\Bigl(
\overline{\widehat{\phi}_{+,1}}\,r_2^{\,2}
+
2\widehat{\phi}_{+,2}\overline{r_1}r_2\Bigl)
+
\Bigl(\overline{\widehat{\phi}_{+,1}}\widehat{\phi}_{+,2}r_2
+
\widehat{\phi}_{+,2}^{\,2}\overline{r_1}
\Bigr)
\Bigr\}
\\
&-i\frac{\log t}{2t^2}
\Bigl\{
2(\partial_\xi
\overline{\Phi})(\partial_\xi r_2)
+
(\overline{\partial_\xi^2
\Phi})r_2
\Bigr\}
+
\frac{(\log t)^2}{2t^2}
(
\overline{\partial_\xi  \Phi})^{2}
r_2
+\frac1{2t^2}R_2(t),
\end{aligned}
\label{4.4}
\end{equation}
where
\[
	R_1(t) =-e^{-i\Phi \log t}\partial_\xi^2 (e^{i\Phi \log t}\widehat\phi_{+,1}), 
\]
\[
	R_2(t) =-e^{-i\overline{\Phi} \log t}\partial_\xi^2 (e^{i\overline{\Phi} \log t}\widehat\phi_{+,2}).
\]

\subsection{Existence for large times}
We show that, for sufficiently small data,
\eqref{4.3} and \eqref{4.4} have a solution on $[2,\infty)$.
The choice of $2$ as the lower endpoint is not essential;
any fixed positive lower endpoint could be used.
We choose $[2,\infty)$ because $\log t$ is comparable to
$\langle\log t\rangle$ on this interval.
This slightly simplifies the estimates.

Let $0<\beta_-<\beta_+\le\beta_\infty$ and
$\alpha\in(0,1/2)$.
In the proof of Theorem \ref{thm2}, we will apply the result
below with different choices of these parameters in the
existence and uniqueness arguments.
We therefore leave them free here.
For $t\in [1,\infty)$, we define the function space $Y_{\mathrm{F}}(t)$ by 
\begin{equation}
Y_{\mathrm{F}}(t)=\left\{\phi\in {{\mathcal S}}'(\R)
 ; \|\phi\|_{Y_{\mathrm{F}}(t)}=\|\mathcal{F}^{-1} E_{\mathrm{F}}(t)\widehat\phi\|_{L_x^2}<\infty\right\},\label{Y2} 
\end{equation}
where
\begin{equation}
E_{\mathrm{F}}(t,\xi)=\langle \xi \rangle^{5/2}e^{\sigma_{\mathrm{F}}(t)|\xi|},\label{E2}
\end{equation}
and 
\begin{equation}\label{E:defsF}
	\sigma_{\mathrm{F}}(t)=\beta_+-\delta_\beta- \delta_\beta t^{-\gamma},
\end{equation}
where $\delta_\beta= \frac{\beta_+-\beta_-}3>0$ 
and $\gamma=1/4$ as in the initial value problem. 
Note that 
\[
	\| f\|_{Y_{\mathrm{F}}(t)} \sim \| f \|_{\mathcal{H}_{\sigma_{\mathrm{F}}(t)}^{5/2}}
\]
and $\mathcal{H}_{\sigma_{\mathrm{F}}(t)}^{5/2} $ is an algebra.
Note that these definitions depend on the choice of
$\beta_\pm$.
We remark that $\sigma_{\mathrm{F}}(t)$ is monotone increasing for $t\ge1$ and we have the relation
\[
	\beta_\infty\ge \beta_+ > \beta_+ - \delta_\beta = \lim_{t\to\infty} \sigma_{\mathrm{F}}(t)
	> \sigma_{\mathrm{F}}(1) = \beta_+ - 2\delta_\beta = \beta_- + \delta_\beta > \beta_->0.
\]

To solve \eqref{4.3}--\eqref{4.4},
 we define the function space 
\[
W_{T,\rho}
:=
\Bigl\{
(r_1,r_2)\in C([T,\infty);L^2)^2
\; ; \;
\|(r_1,r_2)\|_{W_T}\le \rho
\Bigr\}
\]
for $\rho>0$ and $T\ge2$,
where
\begin{align*}
\lefteqn{\|(r_1,r_2)\|_{W_T}^2}\\
&=
\sup_{t\ge T}
\left\{t^{2\alpha}
\sum_{j=1}^{2}
\left(\|r_j(t)\|_{Y_{\mathrm{F}}(t)}^2
+
\int_t^\infty
|\sigma_{\mathrm{F}}'(\tau)|
\,
\||\partial_\xi|^{\frac12}r_j(\tau)\|_{Y_{\mathrm{F}}(\tau)}^2
\,d\tau\right)\right\}.
\end{align*}

\begin{proposition}\label{prop2}
Let $\beta_\infty\ge \beta_+>\beta_->0$, $\alpha\in(0,1/2)$ and 
$\varepsilon$ be as in Theorem \ref{thm2}.
There exist $\varepsilon_{\mathrm{asym}}=\varepsilon_{\mathrm{asym}}(\beta_+,\beta_-,\alpha)>0$ and $C>0$ such that 
if $\varepsilon\le\varepsilon_{\mathrm{asym}}$ 
then there exists a global solution 
$(r_1,r_2)\in C([2,\infty);{{\mathcal H}}_{\beta_-+\delta_\beta}^1)^2$ 
to (\ref{4.3})-(\ref{4.4}) satisfying 
\[
\sum_{j=1}^{2}
\left\{\|r_j(t)\|_{Y_{\mathrm{F}}(t)}
+
\left(\int_t^\infty
|\sigma_{\mathrm{F}}'(\tau)|
\,
\||\partial_\xi|^{\frac12}r_j(\tau)\|_{Y_{\mathrm{F}}(\tau)}^2
\,d\tau\right)^{\frac12}\right\}
\lesssim\varepsilon t^{-\alpha}
\]
for $t\ge 2$. Further, the solution is unique in $W_{T,2C\varepsilon}$, for any $T\ge2$.
\end{proposition}

\begin{proof}[Proof of Proposition \ref{prop2}] 
We prove this proposition by the Banach fixed point theorem. 
We define the map ${{\mathcal B}}$ by 
\[
(r_1,r_2)
:={{\mathcal B}}(\widetilde r_1,\widetilde r_2),
\qquad(\widetilde r_1,\widetilde r_2)
\in W_{T,\rho},
\]
where $(r_1,r_2)$ solves the linearized problem associated
with \eqref{4.3}--\eqref{4.4} and tends to zero as
$t\to\infty$. More precisely,
\[
r_j(t)
=i\int_t^\infty
U(-t^{-1}+\tau^{-1})
N_j\bigl(\tau,\widetilde r_1(\tau),\widetilde r_2(\tau)\bigr)
\,d\tau,
\]
where 
\[
	N_1 (t,r_1,r_2) = N_1(t,r_1,r_2; \widehat{\phi}_{+,1}, \widehat{\phi}_{+,2})
\]
and
\[
	N_2 (t,r_1,r_2) = N_2(t,r_1,r_2; \widehat{\phi}_{+,1}, \widehat{\phi}_{+,2})
\]
denote the right-hand sides of \eqref{4.3} and
\eqref{4.4}, respectively.
The corresponding differential equations are
\begin{equation}\label{5.3}
\begin{aligned}
&i\partial_t r_1
+\frac{1}{2t^2}\partial_\xi^2 r_1
= N_1(t,\widetilde r_1,\widetilde r_2),\\
&i\partial_t r_2
+\frac{1}{2t^2}\partial_\xi^2 r_2
= N_2(t,\widetilde r_1,\widetilde r_2).
\end{aligned}
\end{equation}

We prove that, for sufficiently small
$\varepsilon_{\mathrm{asym}}>0$, there exists $C>0$,
independent of $T\ge2$, such that $\mathcal B$ is a
contraction on $W_{T,2C\varepsilon}$ for every $T\ge2$.

Let us prove that
${\mathcal B}$ is a map from $W_{T,\rho}$ to itself. 
Pick $(\widetilde{r}_1,\widetilde{r}_2)\in W_{T,\rho}$. 
Applying the Fourier transform to the two equations in
\eqref{5.3}, multiplying by
$E_{\mathrm F}^2\overline{\mathcal F r_1}$ and
$E_{\mathrm F}^2\overline{\mathcal F r_2}$, respectively,
taking imaginary parts, and integrating over $\eta$,
we obtain
\begin{equation}\label{4.5}
\frac12
\frac{d}{dt}
\|r_1(t)\|_{Y_{\mathrm{F}}(t)}^2
-|\sigma_{\mathrm{F}}'(t)|
\,
\||\partial_\xi|^{\frac12}r_1(t)\|_{Y_{\mathrm{F}}}^2
=
\Im
\int_{\mathbb R}
E_{\mathrm{F}} \mathcal{F}N_1 
E_{\mathrm{F}} \overline{\mathcal{F}r_1}
\,d\eta,
\end{equation}
\begin{equation}\label{4.6}
\frac12
\frac{d}{dt}
\|r_2(t)\|_{Y_{\mathrm{F}}}^2
-|\sigma_{\mathrm{F}}'(t)|
\,
\||\partial_\xi|^{\frac12}r_2(t)\|_{Y_{\mathrm{F}}}^2=
\Im
\int_{\mathbb R}
E_{\mathrm{F}}\mathcal{F}N_2 
E_{\mathrm{F}}\overline{\mathcal{F}r_2}
\,d\eta.
\end{equation}
We estimate the right-hand sides of these identities.
Since
$\widehat{\phi}_{+,1},\widehat{\phi}_{+,2}
\in\mathcal H_{\beta_+}$ and
$\Phi\in\mathcal H_\beta^k$ for all $k\ge0$ and
$\beta\in[0,\beta_+)$, these functions and their derivatives
belong to $\mathcal H_{\sigma_{\mathrm F}(t)}^{5/2}$.
The terms involving derivatives of the unknown functions
require special care. They are
\[
-\frac{\log t}{t^2}\Re
\int_{\mathbb R}
E_{\mathrm F}
\mathcal F\bigl((\partial_\xi\Phi)
(\partial_\xi\widetilde r_1)\bigr)
E_{\mathrm F}\overline{\mathcal F r_1}
\,d\eta
\]
and
\[
-\frac{\log t}{t^2}\Re
\int_{\mathbb R}
E_{\mathrm F}
\mathcal F\bigl(\overline{\partial_\xi\Phi}
(\partial_\xi\widetilde r_2)\bigr)
E_{\mathrm F}\overline{\mathcal F r_2}
\,d\eta.
\]
We estimate these terms by an argument similar to that in
\cite[pp.~659--660]{HKN}.
We then obtain
\[
\begin{aligned}
\lefteqn{\left|(\mathrm{R.H.S.\ of}\ (\ref{4.5}))\right|}\qquad\\
\lesssim\;&
\left(\rho^3t^{-3\alpha-1}+\varepsilon\rho^2t^{-2\alpha-1}
+\varepsilon^2\rho t^{-\alpha-1}+\varepsilon^2\rho (\log t) t^{-\alpha-2}
\right.\\
&\qquad\left.
+\varepsilon^2\rho (\log t)^2 t^{-\alpha-2}
+\varepsilon(1+\varepsilon^4)(\log t)^2 t^{-2}\right)
\|r_1(t)\|_{Y_{\mathrm{F}}}\\
&+
\varepsilon^2(\log t) t^{-2}
\||\partial_\xi|^{\frac12}\widetilde{r}_1(t)\|_{Y_{\mathrm{F}}}
\||\partial_\xi|^{\frac12}r_1(t)\|_{Y_{\mathrm{F}}}.
\end{aligned}
\]
Combining this estimate with \eqref{4.5} and integrating from $t$ to $\infty$, we obtain
\begin{align*}
\lefteqn{\|r_1(t)\|_{Y_{\mathrm{F}}(t)}^2
+
2\int_t^\infty
|\sigma_{\mathrm{F}}'(\tau)|
\,
\||\partial_\xi|^{\frac12}r_1(\tau)\|_{Y_{\mathrm{F}}}^2
\,d\tau}\\
&\le
C\int_t^{\infty}
\Big\{\rho^3\tau^{-3\alpha-1}+\varepsilon\rho^2\tau^{-2\alpha-1}
+\varepsilon^2\rho \tau^{-\alpha-1}+\varepsilon^2\rho (\log \tau) \tau^{-\alpha-2}
\\
&\qquad
+\varepsilon^2\rho (\log \tau)^2 \tau^{-\alpha-2}
+\varepsilon(1+\varepsilon^4)(\log \tau)^2 \tau^{-2}\Big\}
\|r_1(\tau)\|_{Y_{\mathrm{F}}}d\tau\\
&\quad +C\varepsilon^2
\int_t^\infty
|\sigma_{\mathrm{F}}'(\tau)|
\||\partial_\xi|^{\frac12}\widetilde{r}_1(\tau)\|_{Y_{\mathrm{F}}}
\||\partial_\xi|^{\frac12}r_1(\tau)\|_{Y_{\mathrm{F}}}
\,d\tau\\
&\le
C\int_t^{\infty}
\Big\{\rho^3\tau^{-3\alpha-1}+\varepsilon\rho^2\tau^{-2\alpha-1}
+\varepsilon^2\rho \tau^{-\alpha-1}+\varepsilon^2\rho (\log \tau) \tau^{-\alpha-2}
\\
& \qquad
+\varepsilon^2\rho (\log \tau)^2 \tau^{-\alpha-2}
+\varepsilon(1+\varepsilon^4)(\log \tau)^2 \tau^{-2}\Big\}
\|r_1(\tau)\|_{Y_{\mathrm{F}}}d\tau\\
&\quad +C\varepsilon^2
\int_t^\infty
|\sigma_{\mathrm{F}}'(\tau)|
\||\partial_\xi|^{\frac12}\widetilde{r}_1(\tau)\|_{Y_{\mathrm{F}}}^2
\,d\tau\\
&\quad +C\varepsilon^2
\int_t^\infty
|\sigma_{\mathrm{F}}'(\tau)|
\||\partial_\xi|^{\frac12}r_1(\tau)\|_{Y_{\mathrm{F}}}^2
\,d\tau
\end{align*}
for $t\ge T\ge2$.
We now suppose that $C\varepsilon_{\mathrm{asym}}^2\le1$.
With this choice, we have
\begin{align*}
\lefteqn{\|r_1(t)\|_{Y_{\mathrm{F}}}^2
+
\int_t^\infty|\sigma_{\mathrm{F}}'(\tau)|
\,
\||\partial_\xi|^{\frac12}r_1(\tau)\|_{Y_{\mathrm{F}}}^2
\,d\tau}\\
&\le C
\int_t^{\infty}
\Big\{\rho^3\tau^{-3\alpha-1}+\varepsilon\rho^2\tau^{-2\alpha-1}
+\varepsilon^2\rho \tau^{-\alpha-1}+\varepsilon^2\rho (\log \tau) \tau^{-\alpha-2}
\\
&\qquad
+\varepsilon^2\rho (\log \tau)^2 \tau^{-\alpha-2}
+\varepsilon(1+\varepsilon^4)(\log \tau)^2 \tau^{-2}\Big\}
\|r_1(\tau)\|_{Y_{\mathrm{F}}}d\tau\\
&\quad +C\varepsilon^2\rho^2t^{-2\alpha}.
\end{align*}
The same argument gives the corresponding bound for $r_2$.
Therefore, 
\[
\|(r_1,r_2)\|_{W_T}^2
\le
C\|(r_1,r_2)\|_{W_T}
\left(\rho^3+\varepsilon\rho^2 +\varepsilon^2\rho 
+\varepsilon(1+\varepsilon^4)\right)+C\varepsilon^2\rho^2
\]
holds for any choice of $T\ge2$ as long as
\[
	\sup_{t\ge2} t^{\alpha}\int_t^\infty (\log \tau)^2 \tau^{-2+\alpha} d\tau < \infty,
\]
which is valid if $\alpha<\frac12$.
This estimate implies 
\[
\|(r_1,r_2)\|_{W_T}
\le
C\varepsilon + C(\rho^2+\varepsilon\rho
+\varepsilon^2 +\varepsilon)\rho .
\]
Choosing $\rho=2C\varepsilon$ and
$\varepsilon_{\mathrm{asym}}$ sufficiently small so that
the coefficient of $\rho$ in the second term is less
than $1/2$, we find that $\mathcal B$ maps
$W_{T,\rho}$ into itself.

Similarly, after reducing $\varepsilon_{\mathrm{asym}}$
if necessary, we see that $\mathcal B$ is a contraction
on $W_{T,2C\varepsilon}$.
Thus, for each $T\ge2$, the Banach fixed point theorem
gives a unique fixed point in $W_{T,2C\varepsilon}$,
which solves \eqref{4.3}--\eqref{4.4}.

Taking $T=2$ gives the desired solution.
For every $T\ge2$, its restriction to $[T,\infty)$
belongs to $W_{T,2C\varepsilon}$ and is therefore unique
in this class.
This completes the proof of Proposition \ref{prop2}.
\end{proof}

\subsection{Global continuation and uniqueness}
We prove Theorem \ref{thm2} and Corollary \ref{C:bddcond}.

\begin{proof}[Proof of Theorem \ref{thm2}.] 
%
Let us begin with the existence part.
We apply Proposition \ref{prop2} with $\beta_+=\beta_\infty$, $\beta_-=\frac{\beta_0+\beta_\infty}2$, and $\alpha=1/4$. 
One sees that if $\varepsilon \le \varepsilon_{\mathrm{asym}} (\beta_\infty,\frac{\beta_0+\beta_\infty}2, \tfrac14)$ then
there exists a solution $(u_1(t),u_2(t)) \in C([2,\infty);L^2)^2$ to \eqref{NLS} with
\begin{equation}\label{E:thm2pf1}
	 \| v_1 e^{-i\Phi \log t} - \widehat{\phi}_{+,1}\|_{\mathcal{H}_{\beta_0+4\delta}} + 	 \| v_2 e^{-i\overline{\Phi} \log t} - \widehat{\phi}_{+,2}\|_{\mathcal{H}_{\beta_0+4\delta}} \le C \varepsilon t^{-\frac14}
\end{equation}
for $t\ge2$, where
$v_j(t)=D(t)^{-1}M(t)^{-1}u_j(t)$ and
$\delta=(\beta_\infty-\beta_0)/6>0$.
Moreover,
$v_j\in C([2,\infty);\mathcal H_{\beta_0+4\delta}^1)$.
Using the embedding $\mathcal H_{\beta_0+4\delta}\hookrightarrow
\mathcal H^1_{\beta_0+3\delta}$ and Lemma \ref{L:composite}, we have 
\begin{equation}\label{E:thm2pf2}
	 \| v_1  - \widehat{\phi}_{+,1}e^{i\Phi \log t}\|_{\mathcal{H}_{\beta_0+3\delta}^1} + 	 \| v_2 - \widehat{\phi}_{+,2} e^{i\overline{\Phi} \log t}  \|_{\mathcal{H}_{\beta_0+3\delta}^1} \le C \varepsilon t^{-\frac14+C\varepsilon^2}
\end{equation}
for $t\ge2$. 
In particular, this implies
\[
	\| v_1 (2)\|_{\mathcal{H}_{\beta_0+3\delta}} + 	 \| v_2 (2)\|_{\mathcal{H}_{\beta_0+3\delta}} \lesssim \varepsilon.
\]
Note that
\[
	\|v_j(2)\|_{\mathcal{H}_{\beta_0+3\delta}}\sim \|  u_j(2) \|_{\mathcal{X}_{\beta_0+3\delta}}.
\]
Hence, we see from Lemma \ref{L:LWP} with
$\beta=\beta_0+3\delta$, $t_0=2$ and $T=2$
that
there exists 
\[
	\varepsilon_{\mathrm{loc}}' \in (0, \varepsilon_{\mathrm{asym}} (\beta_\infty,\tfrac{\beta_0+\beta_\infty}2, \tfrac14)]
\] such that
if $\varepsilon$ satisfies
$\varepsilon \le \varepsilon_{\mathrm{loc}}'$ then the solution $u(t)=(u_1(t),u_2(t))$ can be continued to $t=0$ with the estimate
\begin{equation}\label{E:thm2localbound}
	\sup_{t\in[0,2]}\sum_{j=1}^2\| u_j(t) \|_{\mathcal{X}_{\beta_0+3\delta}} \lesssim \varepsilon.
\end{equation}
We define $\phi_0 := u(0) \in (L^2_{\beta_0+3\delta})^2 \subset (L^2_{\beta_0})^2$. Then, we have the desired  estimate
\[
	\|\phi_0\|_{L^2_{\beta_0} \times L^2_{\beta_0}}
	\le \|u(0)\|_{L^2_{\beta_0+3\delta} \times L^2_{\beta_0+3\delta}}
	\lesssim \varepsilon.
\]

The extra exponential weight $3\delta$ in the estimate
for $\phi_0$ allows us to improve the decay rate in
\eqref{E:thm2pf2} and prove \eqref{E:FVPasym}.

Choose $$\varepsilon_0'\in(0,\varepsilon_{\mathrm{loc}}']$$
sufficiently small so that Theorem \ref{thm1}, with
$(\beta_0,\beta_\infty)$ replaced by
$(\beta_0+3\delta,\beta_0)$, applies to
$\phi_0=u(0)$ whenever $\varepsilon\le\varepsilon_0'$.
Let $u^{\mathrm{IVP}}$ denote the resulting global solution.
By construction,
\[
u^{\mathrm{IVP}}(0)=u(0)=\phi_0.
\]
Moreover, both $u^{\mathrm{IVP}}$ and $u$ belong to the
uniqueness class
$C([0,\infty);(\mathcal X_0^{1/6})^2)$.
Hence, by Lemma \ref{L:unique},
\[
u^{\mathrm{IVP}}=u
\qquad\text{on }[0,\infty).
\]
Thus, the asymptotic estimates obtained in the proof of
Theorem \ref{thm1} apply to the present solution $u$.

More precisely, \eqref{E:thm1pfgoal1} and
\eqref{E:thm1pfgoal2} give asymptotic states
$\widetilde{\phi}_{+,1},\widetilde{\phi}_{+,2}
\in L^2_{\beta_0}$ with
$\widehat{\widetilde{\phi}}_{+,j}
\in\mathcal H_{\beta_0}^1$, $j=1,2$.
Set
\[
\widetilde{\Phi}
:=
\widehat{\widetilde{\phi}}_{+,1}
\overline{\widehat{\widetilde{\phi}}_{+,2}}.
\]
Then
\begin{multline}\label{E:thm2pf3}
\left\|
v_1(t)-\widehat{\widetilde{\phi}}_{+,1}
e^{i\widetilde{\Phi}\log t}
\right\|_{\mathcal H_{\beta_0}^1}\\
+
\left\|
v_2(t)-\widehat{\widetilde{\phi}}_{+,2}
e^{i\overline{\widetilde{\Phi}}\log t}
\right\|_{\mathcal H_{\beta_0}^1}
\lesssim
\varepsilon t^{-1+C\varepsilon^2}(\log t)^3
\end{multline}
for $t\ge2$.
We now show that these asymptotic states coincide with
the prescribed ones.
Combining \eqref{E:thm2pf3} with \eqref{E:thm2pf2},
we obtain
\[
\begin{aligned}
&
\left\|
\widehat{\phi}_{+,1}
-\widehat{\widetilde{\phi}}_{+,1}
e^{i(\widetilde{\Phi}-\Phi)\log t}
\right\|_{\mathcal H_{\beta_0}^1}\\
&\quad+
\left\|
\widehat{\phi}_{+,2}
-\widehat{\widetilde{\phi}}_{+,2}
e^{i(\overline{\widetilde{\Phi}}-\overline{\Phi})\log t}
\right\|_{\mathcal H_{\beta_0}^1}
=O(t^{-\frac14+C\varepsilon^2})
\end{aligned}
\]
as $t\to\infty$.
Since
\[
\widetilde{\Phi}
=
\widehat{\widetilde{\phi}}_{+,1}
e^{i(\widetilde{\Phi}-\Phi)\log t}
\overline{
\widehat{\widetilde{\phi}}_{+,2}
e^{i(\overline{\widetilde{\Phi}}-\overline{\Phi})\log t}
},
\]
the preceding estimate and the algebra property of
$\mathcal H_{\beta_0}^1$ give
\[
\begin{aligned}
\|\Phi-\widetilde{\Phi}\|_{\mathcal H_{\beta_0}^1}
&\lesssim
\left\|
\widehat{\phi}_{+,1}
-\widehat{\widetilde{\phi}}_{+,1}
e^{i(\widetilde{\Phi}-\Phi)\log t}
\right\|_{\mathcal H_{\beta_0}^1}
\|\widehat{\phi}_{+,2}\|_{\mathcal H_{\beta_0}^1}\\
&\quad+
\left\|
\widehat{\widetilde{\phi}}_{+,1}
e^{i(\widetilde{\Phi}-\Phi)\log t}
\right\|_{\mathcal H_{\beta_0}^1}
\left\|
\widehat{\phi}_{+,2}
-\widehat{\widetilde{\phi}}_{+,2}
e^{i(\overline{\widetilde{\Phi}}-\overline{\Phi})\log t}
\right\|_{\mathcal H_{\beta_0}^1}\\
&=O(t^{-\frac14+2C\varepsilon^2}).
\end{aligned}
\]

Choose
$$\varepsilon_{\mathrm{asym}}'\in(0,\varepsilon_0']$$
sufficiently small so that $2C\varepsilon^2<1/4$
whenever $\varepsilon\le\varepsilon_{\mathrm{asym}}'$.
Since $\Phi-\widetilde{\Phi}$ is independent of $t$,
the preceding estimate implies
$\Phi=\widetilde{\Phi}$.
Substituting this identity into the earlier estimate yields
\[
\widehat{\phi}_{+,j}
=\widehat{\widetilde{\phi}}_{+,j},
\qquad j=1,2.
\]
Thus, the asymptotic states coincide with the prescribed
ones, and \eqref{E:thm2pf3} gives the desired estimate
\eqref{E:FVPasym}.
The bound \eqref{E:thm2bound0} follows from
\eqref{E:thm1bound} and \eqref{E:thm2localbound}.

We now prove uniqueness.
Let $\widetilde{u}=(\widetilde{u}_1,\widetilde{u}_2)$ be another solution to \eqref{NLS} on $[T_0,\infty)$ for some $T_0\ge2$. Suppose that there exists $C_0>0$ such that
\begin{equation}
\sum_{j=1}^2
\left\|
D(t)^{-1}M(t)^{-1}
\bigl(\widetilde{u}_j(t)-u_{\mathrm{ap},j}^+(t)\bigr)
\right\|_{\mathcal H_{\beta_0}}
\le C_0 t^{-\alpha_0}\label{unique}
\end{equation}
for all $t\ge T_0$. 
We apply the uniqueness part of Proposition \ref{prop2}
with $\beta_+=\beta_0$, $\beta_-=\beta_0/2$, and
$\alpha=\alpha_0/2$.
Here $Y_{\mathrm F}$, $\sigma_{\mathrm F}$, and $W_T$
are defined using these new parameters.
For $\varepsilon>0$, it suffices to show that both
\[
(r_1,r_2)
:=
\bigl(
v_1e^{-i\Phi\log t}-\widehat{\phi}_{+,1},
v_2e^{-i\overline{\Phi}\log t}-\widehat{\phi}_{+,2}
\bigr)
\]
and
\[
(\widetilde r_1,\widetilde r_2)
:=
\bigl(
\widetilde v_1e^{-i\Phi\log t}-\widehat{\phi}_{+,1},
\widetilde v_2e^{-i\overline{\Phi}\log t}
-\widehat{\phi}_{+,2}
\bigr)
\]
belong to $W_{T,2C\varepsilon}$ for some $T\ge T_0$,
where
\[
\widetilde v_j(t)
:=D(t)^{-1}M(t)^{-1}\widetilde u_j(t).
\]
With this choice of $\beta_\pm$, we have
\[
\sigma_{\mathrm F}(t)
=\frac{5\beta_0}{6}-\frac{\beta_0}{6}t^{-1/4}
<\frac{5\beta_0}{6}<\beta_0.
\]
Set $A:=\mathcal H_{5\beta_0/6}^{3}$.
Then $A$ is an algebra, and
\[
\|f\|_A\lesssim\|f\|_{\mathcal H_{\beta_0}}.
\]
Moreover,
\[
\|f\|_{Y_{\mathrm F}(t)}
+
\bigl\||\partial_\xi|^{1/2}f\bigr\|_{Y_{\mathrm F}(t)}
\lesssim\|f\|_A
\]
uniformly for $t\ge2$.

Since $\|\Phi\|_A\lesssim\varepsilon^2$,
the assumed asymptotic estimate (\ref{unique}) and
Lemma \ref{L:composite} give
\[
\sum_{j=1}^2\|\widetilde r_j(t)\|_A
\lesssim C_0t^{-\alpha_0+C\varepsilon^2}.
\]
Consequently,
\[
t^{\alpha_0}
\sum_{j=1}^2
\|\widetilde r_j(t)\|_{Y_{\mathrm F}(t)}^2
\lesssim
t^{\alpha_0}
\sum_{j=1}^2\|\widetilde r_j(t)\|_A^2
\lesssim
C_0^2t^{-\alpha_0+C\varepsilon^2}.
\]
Also, since
$|\sigma_{\mathrm F}'(\tau)|\lesssim\tau^{-5/4}$,
we obtain
\[
\begin{aligned}
&t^{\alpha_0}\int_t^\infty
|\sigma_{\mathrm F}'(\tau)|
\bigl\||\partial_\xi|^{1/2}\widetilde r_j(\tau)
\bigr\|_{Y_{\mathrm F}(\tau)}^2\,d\tau\\
&\qquad\lesssim
t^{\alpha_0}\int_t^\infty
\tau^{-5/4}\|\widetilde r_j(\tau)\|_A^2\,d\tau\\
&\qquad\lesssim
C_0^2t^{-\frac14-\alpha_0+C\varepsilon^2}
\end{aligned}
\]
for $t\ge T_0$, provided that $\varepsilon$ is
sufficiently small.
Choose
$$\varepsilon_{\mathrm{uniq}}
\in(0,\varepsilon_{\mathrm{asym}}']$$
sufficiently small so that the two powers
$-\alpha_0+C\varepsilon^2$ and
$-\frac14-\alpha_0+C\varepsilon^2$
are negative whenever
$\varepsilon\le\varepsilon_{\mathrm{uniq}}$.
This choice is independent of the particular solutions.
It follows that
\[
\|(\widetilde r_1,\widetilde r_2)\|_{W_T}\to0
\qquad\text{as }T\to\infty.
\]
The same convergence for $(r_1,r_2)$ follows from
\eqref{E:FVPasym}.

Define
\[
\varepsilon_1
:=
\min\left\{
\varepsilon_{\mathrm{uniq}},
\varepsilon_{\mathrm{asym}}
\left(\beta_0,\frac{\beta_0}{2},\frac{\alpha_0}{2}\right)
\right\}.
\]
If $0<\varepsilon\le\varepsilon_1$, we can choose
$T\ge T_0$ sufficiently large so that both
$(r_1,r_2)$ and $(\widetilde r_1,\widetilde r_2)$
belong to $W_{T,2C\varepsilon}$.
The uniqueness in Proposition \ref{prop2} then gives
\[
(r_1,r_2)=(\widetilde r_1,\widetilde r_2)
\qquad\text{on }[T,\infty),
\]
and hence $u=\widetilde u$ on this interval.

When $\varepsilon=0$, the same conclusion follows from
the contraction argument in the proof of Proposition
\ref{prop2}, applied on $W_{T,\rho}$ with a sufficiently
small $\rho>0$ and a sufficiently large $T$.

By Lemma \ref{L:unique}, the two solutions coincide on
their common interval $[T_0,\infty)$.
Thus, $u$ provides the unique extension of $\widetilde u$
to $[0,\infty)$. This completes the proof of Theorem \ref{thm2}.
\end{proof}

We finally give a proof of Corollary \ref{C:bddcond}.

\begin{proof}[Proof of Corollary \ref{C:bddcond}]
Suppose first that $\Im\Phi=\Im(\widehat{\phi}_{+,1}\overline{\widehat{\phi}_{+,2}})\equiv0$.
For $t\ge2$, the uniform $L^2$ bound (\ref{case1}) follows
from \eqref{E:FVPasym} and the unitarity of $M(t)$
and $D(t)$.
For $0<t\le2$, (\ref{case1}) follows from \eqref{E:thm2bound0}.

If $\Im\Phi\not\equiv0$, continuity of $\Phi$ gives a bounded
interval on which $\Im\Phi$ has a fixed nonzero sign
and $|\Im\Phi|$ is bounded below by a positive constant.
On a smaller interval, if necessary, the absolute value
of the corresponding asymptotic amplitude is also
bounded below by a positive constant.
Hence, the corresponding component of $u_{\mathrm{ap}}^+$
has $L^2$ norm bounded below by $Ct^c$ for some $c>0$.
Combining this lower bound with \eqref{E:FVPasym}
proves (\ref{case2}). 
This completes the proof of Corollary \ref{C:bddcond}.
\end{proof}

\subsection*{Acknowledgments}

S.M. was supported by JSPS KAKENHI Grant Number 24K00529.
J.S. was supported by JSPS KAKENHI Grant Number 25H00597.
K.U. was supported by JSPS KAKENHI Grant Numbers 24K00529 and 24K06805.
S.M. also thanks OpenAI for providing complimentary access to ChatGPT through the ChatGPT for Academic Researchers program.

%
%

\subsection*{AI Declaration}

The authors used ChatGPT (OpenAI) during the preparation of this article.
It was used to assist with translating drafts
written in the authors' native language into English, improving the organization
and exposition, checking the consistency of assumptions and
statements, and reviewing existing proofs, including suggesting
local corrections and clarifications.

The authors have checked the mathematical arguments and
reviewed and revised the AI-assisted material, and take full
responsibility for the content of this article.

\end{document}